\documentclass[11pt]{amsart}

\usepackage{amsmath,amssymb,amsfonts,amsthm}
\usepackage[
    left=1.0in,
    right=1.0in,
    top=1.0in,
    bottom=1.0in
]{geometry}

\usepackage[utf8]{inputenc}
\usepackage[T1]{fontenc}
\usepackage{enumitem}
\usepackage[colorlinks=true,linkcolor=blue,citecolor=blue,urlcolor=blue]{hyperref}
\usepackage{comment}

\newtheorem{theorem}{Theorem}[section]
\newtheorem{proposition}[theorem]{Proposition}
\newtheorem{lemma}[theorem]{Lemma}
\newtheorem{corollary}[theorem]{Corollary}
\theoremstyle{definition}
\newtheorem{definition}[theorem]{Definition}
\newtheorem{example}[theorem]{Example}
\theoremstyle{remark}
\newtheorem{remark}[theorem]{Remark}
\theoremstyle{plain}
\newtheorem{theoremA}{Theorem}

\numberwithin{equation}{section}
\hypersetup{pdftitle={Local solvability of a Hardy-type fractional heat equation on Carnot groups in Lebesgue spaces}}

\allowdisplaybreaks

\begin{document}

\title[Local solvability of a Hardy-type fractional heat equation on Carnot groups]{A Characterization of Local Solvability in Lebesgue Spaces for a Hardy-Type Fractional Heat Equation on Carnot Groups}

\author{Brandon Carhuas-Torre}
\address{Departamento de Matem\'atica, Universidade Federal do Esp\'irito Santo, Vit\'oria-ES, Brazil}
\email{brandoncarhuas394@gmail.com}

\author{Ricardo Castillo}
\address{Departamento de Matem\'atica, Facultad de Ciencias, Universidad del B\'io-B\'io, Concepci\'on, Chile}
\email{rcastillo@ubiobio.cl}

\author{Ricardo Freire}
\address{Departamento de Ci\^encias Exatas e Tecnol\'ogicas, Universidade Estadual do Sudoeste da Bahia, Vit\'oria da Conquista-BA, Brazil}
\email{ricardo.silva@uesb.edu.br}

\author{Vishvesh Kumar}
\address{Department of Mathematical Sciences, Indian Institute of Technology (BHU), Varanasi, Uttar Pradesh, 221005, India}
\email{vishveshmishra@gmail.com}

\author{Miguel Loayza}
\address{Departamento de Matem\'atica, Universidade Federal de Pernambuco, Recife-PE, Brazil}
\email{miguel.loayza@ufpe.br}

\subjclass[2020]{Primary 35A01; Secondary 35K58, 35R03, 35R11}

\keywords{Hardy parabolic equation, Carnot groups, fractional sub-Laplacian, local existence, nonexistence, Lebesgue spaces, critical exponent}

\date{\today}

\begin{abstract}
We study the local-in-time solvability of the Hardy-type fractional heat equation $u_t+(-\mathcal L)^{\alpha/2}u=|x|_{\mathbb G}^{-\gamma}f(u)$ on a Carnot group $\mathbb G$ of homogeneous dimension $Q$, where $\mathcal L$ is a sub-Laplacian, $|\cdot|_{\mathbb G}$ is a homogeneous norm, $0<\alpha\le 2$, $0<\gamma<\min\{\alpha,Q\}$, and $f$ is a nonnegative, continuous and non-decreasing function. The initial data are nonnegative functions in $L^r(\mathbb G)$, $r\ge1$. We show that the exponent
\[
 p^\star=1+\frac{r(\alpha-\gamma)}{Q}
\]
is critical in the following sense. Suppose that either $r>1$ and $\gamma>Q/r$, or $r>1$, $\gamma\leq Q/r$ and $\limsup_{t\to0^+}t^{-1}f(t)<\infty$. Then the problem admits a local solution for every nonnegative initial datum in $L^r(\mathbb G)$ if and only if
\[
 \limsup_{t\to\infty}t^{-p^\star}f(t)<\infty.
\] 
In the case $r=1$, under a suitable condition at the origin, we show that local solvability for all nonnegative initial data in $L^1(\mathbb G)$ is equivalent to the integral condition $$\int_1^\infty\sigma^{-p^\star}\sup_{1\le t\le\sigma}(f(t)/t)\,d\sigma<\infty.$$
In particular, in the Euclidean setting with $\alpha=2$, we obtain a sharp characterization of local solvability in the cases where the results of Castillo, Guzm\'an-Rea, and Loayza \cite{CASTILLO1} were almost sharp. Moreover, unlike the approach adopted in \cite{Castillo2025}, our method works directly in the Lebesgue space $L^r(\mathbb{G})$.
\end{abstract}

\maketitle
\markboth{B. CARHUAS-TORRE ET AL.}{HARDY-TYPE FRACTIONAL HEAT EQUATION ON CARNOT GROUPS}

\section{Introduction}\label{sec-intro}

Let $\mathbb G$ be a Carnot group with homogeneous dimension $Q$, let $\mathcal L$ be a sub-Laplacian on $\mathbb G$ and let $|\cdot|_{\mathbb G}$ be a homogeneous norm on $\mathbb G$ (see Section~\ref{section2} for the precise definitions). We consider the Cauchy problem
\begin{equation}\label{Eqgeral-1}
\left\{
\begin{array}{ll}
u_t + (- \mathcal L)^{\frac{\alpha}{2}} u =  |x|_{\mathbb G}^{-\gamma} f(u), & x\in\mathbb G,\ t\in(0,T), \\[2pt]
u(x,0) =  u_{0}(x), & x\in\mathbb G,
\end{array}
\right.
\end{equation}
where $0<\alpha\le2$, $0<\gamma<\min\{\alpha,Q\}$, $f:[0,\infty)\to[0,\infty)$ is continuous and non-decreasing, and $0\le u_0\in L^r(\mathbb G)$ with $r\ge1$. 

For $\alpha=2$ the operator $(-\mathcal L)^{\alpha/2}$ is simply $-\mathcal L$. 
The Euclidean space $\mathbb R^N$, equipped with the usual addition, with $\mathcal L=\Delta$ denoting the standard Laplacian and $Q=N$, is the unique (up to isomorphism) Carnot group of step one (see \cite[p. 184]{BONFIGLIOLI}). If, in addition, we take $|x|_{\mathbb G}$ to be the usual Euclidean norm, then problem \eqref{Eqgeral-1} includes both the classical and fractional Euclidean Hardy parabolic equations as special cases. Recall that, in the Euclidean setting, equations of the form
$$u_t-\Delta u=|x|^{\sigma}u^p$$
are known as Hardy parabolic equations when $\sigma<0$ and Hénon parabolic equations when $\sigma>0$. These equations have been extensively studied; see, e.g., \cite{BenSlimene,CASTILLO1,HisaSierzega} and the references therein.
Genuinely non-Euclidean examples of Carnot groups include the Heisenberg group $\mathbb H^N$, for which $Q=2N+2$ and $|\cdot|_{\mathbb G}$ can be taken to be the Kor\'anyi norm; more generally, the groups of Heisenberg type with $m$-dimensional horizontal layer and $k$-dimensional centre, for which $Q=m+2k$; and the Engel group, a Carnot group of step three with topological dimension $4$ and $Q=7$. Each of these groups is naturally endowed with a left-invariant sub-Riemannian structure;
for further details, see, e.g.,  \cite[Chapters 3 and 4]{BONFIGLIOLI}, \cite{Hgroupexam} and \cite{engelgroup}.

The weight $|x|_{\mathbb G}^{-\gamma}$ is singular at the identity and decays to zero at infinity.
As we shall see, the interplay between the singularity of the weight at the origin, its decay at infinity and the integrability of the initial data is what determines the answer to the following question: 
\emph{for which nonlinearities $f$ does problem \eqref{Eqgeral-1} have a local-in-time solution for every nonnegative initial datum $u_0\in L^r(\mathbb G)$?}

This question has been extensively studied in the Euclidean setting. Indeed, when $\gamma=0$ and $\alpha=2$, the local theory for semilinear heat equations with initial data in Lebesgue spaces has been developed over several decades; see Weissler \cite{Weissler1,Weissler2,Weissler3,Weissler4}, Brezis and Cazenave \cite{Brezis}, Giga \cite{Giga}, Celik and Zhou \cite{Celik} and Quittner and Souplet \cite{Souplet2}. For the power nonlinearity $f(u)=u^p$, the exponent $p^\star(r)=1+2r/N$ is critical: if $p<p^\star(r)$, or $p=p^\star(r)$ and $r>1$, there is a local solution for every $u_0\in L^r$, whereas if $p>p^\star(r)$, or $p=p^\star(r)$ and $r=1$, there exist nonnegative initial data in $L^r$ for which no local solution exists.  In 2016, Laister, Robinson, Sier\.{z}\c{e}ga and Vidal-L\'opez \cite{Laister1} (see also \cite{Laister2}) established the following characterization of local existence for semilinear heat equations with general non-decreasing source terms and initial data in Lebesgue spaces. 
\begin{theoremA}[{\cite{Laister1}}]\label{thm-Laister}
Let $\Omega\subset\mathbb R^N$ be a smooth bounded domain, let $f:[0,\infty)\to[0,\infty)$ be continuous and non-decreasing, and consider $u_t-\Delta u=f(u)$ in $\Omega$, subject to the homogeneous Dirichlet boundary condition $u|_{\partial\Omega}=0$ and the initial condition $u(0)=u_0$.
\begin{enumerate}[label=(\roman*)]
\item Let $1<r<\infty$. The problem has a local nonnegative solution for every $0\le u_0\in L^r(\Omega)$ if and only if $\limsup_{t\to\infty}t^{-(1+2r/N)}f(t)<\infty$.
\item The problem has a local nonnegative solution for every $0\le u_0\in L^1(\Omega)$ if and only if
$\int_1^\infty \sigma^{-(1+2/N)}F(\sigma)\,d\sigma<\infty$, where $F(\sigma)=\sup_{1\le t\le\sigma}f(t)/t$.
\end{enumerate}
In $\Omega=\mathbb R^N$ the same characterizations hold provided one adds the condition $\limsup_{t\to0^+}f(t)/t<\infty$ (and, in $(ii)$, replaces $F$ by $\sup_{0<t\le\sigma}f(t)/t$).
\end{theoremA}

For the Hardy parabolic equation $u_t-\Delta u=|x|^{-\gamma}f(u)$ in $\mathbb R^N$, Castillo, Guzm\'an-Rea and Loayza \cite{CASTILLO1} showed that the critical exponent becomes $1+r(2-\gamma)/N$ and that two regimes appear: for $\gamma>N/r$ they obtained a complete characterization of local existence, while for $\gamma<N/r$ the behaviour of $f$ near the origin also matters and they obtained almost sharp results. Carhuas-Torre, Castillo, and Loayza \cite{Castillo2025} further improved these results in the framework of uniformly local Lebesgue spaces, eliminating the gap in the previous almost-sharp results and providing a complete characterization of local existence, including the limiting case $\gamma=N/r$. In contrast, our approach works directly in the Lebesgue space $L^r(\mathbb{G})$. See also \cite{Tsusaka} for related results in uniformly local spaces and \cite{HisaSierzega} for optimal conditions on the initial data in the case $f(u)=u^p$, including results for the fractional Laplacian

For the fractional heat equation $u_t+(-\Delta)^{\alpha/2}u=f(u)$ without weight, a characterization in the spirit of \cite{Laister1} was obtained by Li \cite{KLi}, and sharp conditions on the initial measures for general superlinear sources were given by Fujishima, Hisa, Ishige and Laister \cite{FHIL}; see also \cite{CLV} for time-fractional equations and \cite{HisaTakahashi} for optimal singularities of initial data for the Hardy parabolic equation.

Beyond the Euclidean setting, Punzo \cite{Punzo1,Punzo2,Punzo3} extended Weissler's results to the hyperbolic space, to the sphere and to manifolds with negative sectional curvature, and Takahashi and Yamamoto \cite{Takahashi1} obtained sharp solvability conditions on complete Riemannian manifolds with bounded sectional curvature and positive injectivity radius for $f(u)=u^p$. Within the framework of Carnot groups, Pascucci \cite{Pasc2} studied global existence and blow-up for semilinear Cauchy problems. Subsequent works have addressed a variety of related questions, including lifespan estimates on the Heisenberg group \cite{PALMIERI}; necessary and sufficient conditions on the initial data for the solvability of fractional semilinear heat equations on the Heisenberg group, with power nonlinearity $f(u)=u^p$ and $\gamma=0$ \cite{Bui1}; local existence and uniqueness in Sobolev spaces for semilinear heat equations with power nonlinearity and $\gamma=0$ on Carnot groups \cite{HIRAYAMA}; global mild solutions and blow-up for a Hardy--Hénon parabolic equation on the Heisenberg group \cite{CFL-Heisenberg}; and Fujita-type results for a coupled system of Hénon-type equations on Carnot groups \cite{FreireCar}.
 

In view of these considerations, we study the local-in-time solvability of problem \eqref{Eqgeral-1} for initial data in Lebesgue spaces on general Carnot groups, considering diffusion governed by fractional powers of the sub-Laplacian, of order $0<\alpha\leq 2$, general nondecreasing nonlinearities, and a singular Hardy weight. In particular, we extend the results of \cite{Laister1} from the Euclidean setting to Carnot groups. We also extend the results of \cite{CASTILLO1} to this broader geometric setting and address the cases left open in the Euclidean setting. Throughout, we set
\begin{equation}\label{pstar-intro}
p^{\star}=p^\star(\alpha,\gamma,r)=1+\frac{r(\alpha-\gamma)}{Q}.
\end{equation}
The notion of solution is the mild one, given in Definition~\ref{mild-solution} below.

\subsection{Main results}

Our first result concerns local existence.

\begin{theorem}\label{thm-local-existence}
Let $r\ge1$, $0<\alpha\le2$, $0<\gamma<\min\{\alpha,Q\}$, and let $f:[0,\infty)\to[0,\infty)$ be continuous and non-decreasing. Consider the conditions
\begin{equation}\label{hyp-infinity}
\limsup_{t\to\infty} t^{-p^{\star}}f(t)<\infty ,
\end{equation}
\begin{equation}\label{hyp-zero}
\limsup_{t\to 0^+} t^{-q}f(t)<\infty\quad\text{for some } q>1-\frac{\gamma r}{Q},
\end{equation}
\begin{equation}\label{hyp-integral}
\int_1^\infty\sigma^{-1-\frac{\alpha-\gamma}{Q}}F(\sigma)\,d\sigma<\infty,\qquad\text{where } F(\sigma)=\sup_{1\le t\le\sigma}\frac{f(t)}{t}.
\end{equation}
Assume that one of the following holds:
\begin{enumerate}[label=(\roman*)]
\item $r>1$, $\gamma>Q/r$ and \eqref{hyp-infinity};
\item $r>1$, $\gamma\leq Q/r$, \eqref{hyp-infinity} and \eqref{hyp-zero};
\item $r=1$, \eqref{hyp-zero} and \eqref{hyp-integral}.
\end{enumerate}
Then for every $u_0\in L^r(\mathbb G)$ with $u_0\ge 0$ there exists $T>0$ such that problem \eqref{Eqgeral-1} has a nonnegative solution $u\in L^\infty((0,T),L^r(\mathbb G))$. Moreover, $u(t)\to u_0$ in $L^r(\mathbb G)$ as $t\to0^+$.
\end{theorem}

Our second result shows that the conditions in Theorem~\ref{thm-local-existence} are essentially optimal.

\begin{theorem}\label{thm-nonexistence}
Let $r\ge1$, $0<\alpha\le2$, $0<\gamma<\min\{\alpha,Q\}$, and let $f:[0,\infty)\to[0,\infty)$ be continuous and non-decreasing. Assume that one of the following conditions holds:
\begin{enumerate}[label=(\alph*)]
\item $\limsup_{t\to\infty} t^{-p^{\star}}f(t)=\infty$;
\item $\gamma<Q/r$ and $\limsup_{t\to0^+}t^{-(1-\gamma r/Q)}f(t)=\infty$;
\item $r=1$ and $\displaystyle\int_1^\infty\sigma^{-1-\frac{\alpha-\gamma}{Q}}F(\sigma)\,d\sigma=\infty$, where $F(\sigma)=\sup_{1\le t\le\sigma}f(t)/t$;
\item $\gamma=Q/r$ and $\limsup_{t\to0^+}f(t)\,\big(\log\frac1t\big)^{1/r}=\infty$. In particular, this holds if $f(0)>0$;
\item $\gamma\le Q/r$ and there exists $k\ge0$, with $k<\gamma/Q$ if $\gamma<Q/r$ and $k\le\gamma/Q$ if $\gamma=Q/r$, such that
$$
\liminf_{t\to0^+}\,t^{-\left(1-\frac{\gamma r}{Q}\right)}\Big(\log\frac1t\Big)^{k}f(t)>0 .
$$
\end{enumerate}
Then there exists $u_0\in L^r(\mathbb G)$, $u_0\ge0$, such that problem \eqref{Eqgeral-1} has no nonnegative solution in $L^\infty((0,T),L^r(\mathbb G))$ for any $T>0$.
\end{theorem}

Combining Theorems~\ref{thm-local-existence} and \ref{thm-nonexistence} we obtain the following characterization.

\begin{corollary}\label{cor-characterization}
Let $r>1$, $0<\alpha\le2$, $Q/r<\gamma<\min\{\alpha,Q\}$, and let $f:[0,\infty)\to[0,\infty)$ be continuous and non-decreasing. Then problem \eqref{Eqgeral-1} has a local nonnegative solution for every $0\le u_0\in L^r(\mathbb G)$ if and only if $\limsup_{t\to\infty} t^{-p^{\star}}f(t)<\infty$.
\end{corollary}

\begin{corollary}\label{Charactrization2}
Let $r>1$, $0<\alpha\le2$, $0<\gamma \leq Q/r$, $0<\gamma < \alpha$, and let $f:[0,\infty)\to[0,\infty)$ be continuous and non-decreasing with $\limsup_{t\to0^+}f(t)/t<\infty$. Then problem \eqref{Eqgeral-1} has a local nonnegative solution for every $0\le u_0\in L^r(\mathbb G)$ if and only if $\limsup_{t\to\infty} t^{-p^{\star}}f(t)<\infty$.
\end{corollary}

\begin{corollary}\label{cor-L1}
Let $r=1$, $0<\alpha\le2$, $0<\gamma<\min\{\alpha,Q\}$, and let $f:[0,\infty)\to[0,\infty)$ be continuous and non-decreasing with $\limsup_{t\to0^+}f(t)/t<\infty$. Then problem \eqref{Eqgeral-1} has a local nonnegative solution for every $0\le u_0\in L^1(\mathbb G)$ if and only if \eqref{hyp-integral} holds.
\end{corollary}

Indeed, Corollary~\ref{cor-characterization} follows from Theorems~\ref{thm-local-existence} $(i)$ and~\ref{thm-nonexistence} $(a)$. Corollary~\ref{Charactrization2} follows from Theorem~\ref{thm-local-existence} $(ii)$, by taking $q=1$ in \eqref{hyp-zero} (since $1>1-\gamma r/Q$), together with Theorem~\ref{thm-nonexistence} $(a)$. Finally, Corollary~\ref{cor-L1} follows from Theorem~\ref{thm-local-existence} $(iii)$, with $q=1$ in \eqref{hyp-zero}, and Theorem~\ref{thm-nonexistence} $(c)$.
Taken together, these results provide an analogue, for the Hardy-type fractional problem \eqref{Eqgeral-1} on Carnot groups, of the $L^r$ characterization of local existence established by Laister et al. (Theorem~\ref{thm-Laister}).


The following example shows that, for $r=1$, no growth condition of the form $\limsup_{t\to\infty}t^{-p}f(t)<\infty$ can characterize local solvability for every nonnegative initial datum in $L^1(\mathbb G)$.
\begin{example}\label{ex-log}
Let $r=1$, $q_1=1+(\alpha-\gamma)/Q$, $\beta\in\mathbb R$, and $K\geq\max\{e,e^{\beta/q_1}\}$. Consider $f(u)=u^{q_1}[\log(K+u)]^{-\beta}$. Notice that $f$ is non-decreasing. This is clear if
$\beta\leq0$, whereas for $\beta>0$ we have
\[
 \frac{uf'(u)}{f(u)}
 =q_1-\frac{\beta u}{(K+u)\log(K+u)}
 \geq q_1-\frac{\beta}{\log K}\geq0.
\]
Moreover, since $q_1>1$, we have $ \lim_{t\to0^+}\frac{f(t)}{t}=0$. Since the function
$t\mapsto t^{q_1-1}[\log(K+t)]^{-\beta}$
is non-decreasing for sufficiently large $t$ and tends
to infinity as $t\to\infty$, we obtain
\[
 F(\sigma)=\sup_{1\leq t\leq\sigma}\frac{f(t)}{t}
 \approx \sigma^{q_1-1}(\log\sigma)^{-\beta},
 \quad \mbox{ for } \sigma\geq2.
\]
Hence, \eqref{hyp-integral} holds if and only if $\int_2^\infty
 \frac{d\sigma}{\sigma(\log\sigma)^\beta}<\infty,$ that is, if and only if $\beta>1$. By Corollary~\ref{cor-L1}, problem \eqref{Eqgeral-1} admits a local solution for every nonnegative initial datum in $L^1(\mathbb G)$ if and only if $\beta>1$. On the other hand, for every $\beta>0$ and $p>0$, we have
\[
 \lim_{t\to\infty}t^{-p}f(t)
 =
 \begin{cases}
  +\infty, & p<q_1,\\
  0, & p\geq q_1.
 \end{cases}
\]
Thus, the growth condition $\limsup_{t\to\infty}t^{-p}f(t)<\infty$ is satisfied if and only if $p\geq q_1$, independently of $\beta>0$, whereas local solvability for every nonnegative initial datum in $L^1(\mathbb G)$ holds if and only if $\beta>1$.
\end{example}

Our last main result concerns uniqueness. It holds in the class of solutions considered in the proof of Theorem~\ref{thm-local-existence}, under a local Lipschitz condition compatible with \eqref{hyp-infinity}.

\begin{theorem}\label{thm-uniqueness}
Let $r>1$, $0<\alpha\le2$, $0<\gamma<\min\{\alpha,Q\}$, and let $f:[0,\infty)\to[0,\infty)$ satisfy, for some $L>0$,
\begin{equation}\label{hyp-lip}
|f(a)-f(b)|\le L\big(1+a^{p^\star-1}+b^{p^\star-1}\big)|a-b|,\qquad a,b\ge0 .
\end{equation}
Fix $\eta$ as in Lemma~\ref{choice-eta1} if $\gamma>Q/r$, or as in Lemma~\ref{choice-eta2} with $q=1$ if $\gamma\le Q/r$, and let $\beta=\frac Q\alpha(\frac1r-\frac1\eta)$. There exists $\delta>0$, depending only on $\mathbb G,\alpha,\gamma,r,L$ and $\eta$, such that, for every $T>0$ and every $0\le u_0\in L^r(\mathbb G)$, problem \eqref{Eqgeral-1} has at most one solution $u$ on $(0,T)$ with
\begin{equation}\label{uniqueness-class}
\sup_{0<t<T}t^\beta\|u(t)\|_{L^\eta(\mathbb G)}\le\delta.
\end{equation}
Moreover, if in addition the assumptions of Theorem~\ref{thm-local-existence} (i) or (ii) hold, then the solution given by Theorem~\ref{thm-local-existence}, constructed with the same $\eta$, can be chosen to satisfy \eqref{uniqueness-class}.
\end{theorem}

\begin{remark}\label{rem-main}
\begin{enumerate}[label=(\alph*)]
\item \emph{Behaviour of $f$ near the origin.} Let $\omega=1-\gamma r/Q$. If $\gamma<Q/r$, Theorem~\ref{thm-local-existence} $(ii)$, $(iii)$ requires $f(t)\le Ct^q$ near the origin for some $q>\omega$, whereas Theorem~\ref{thm-nonexistence} $(b)$ and $(e)$ give nonexistence if $\limsup_{t\to0^+}t^{-\omega}f(t)=\infty$ or if $\liminf_{t\to0^+}t^{-\omega}(\log\frac1t)^kf(t)>0$ for some $0\le k<\gamma/Q$. In particular, if $f(t)=t^q$ near the origin and $f$ satisfies \eqref{hyp-infinity} (or \eqref{hyp-integral} if $r=1$), then problem \eqref{Eqgeral-1} is locally solvable for every $0\le u_0\in L^r(\mathbb G)$ if and only if $q>\omega$; the borderline power $q=\omega$ is not solvable. The remaining gap concerns functions such as $f(t)=t^{\omega}(\log\frac1t)^{-k}$ with $k\ge\gamma/Q$. If $\gamma=Q/r$, existence holds if $f(t)\le Ct^q$ near the origin for some $q>0$, while, by Theorem~\ref{thm-nonexistence} $(d)$, $(e)$, nonexistence holds if $f(0)>0$ or if $f(t)=(\log\frac1t)^{-k}$ near the origin with $0<k\le1/r$; the case $k>1/r$ is not covered by our results.
\item For $r=1$, condition $(a)$ of Theorem~\ref{thm-nonexistence} implies condition $(c)$, so that $(c)$ is the more general criterion. Indeed, if $f(t_n)\ge n\,t_n^{p^\star}$ with $1\le t_n\to\infty$, then $F(\sigma)\ge f(t_n)/t_n$ for $\sigma\ge t_n$, and $\int_{t_n}^{2t_n}\sigma^{-p^\star}F(\sigma)\,d\sigma\ge c\,t_n^{-p^\star}f(t_n)\ge c\,n$.
\item For the power nonlinearity $f(u)=u^p$ with $p>1$, Theorem~\ref{thm-local-existence} and Theorem~\ref{thm-nonexistence} $(a)$ show that, when $r>1$ and $\gamma>Q/r$, the problem is locally solvable for every $0\le u_0\in L^r(\mathbb G)$ if and only if $p\le p^\star$. When $r=1$, Corollary~\ref{cor-L1} shows that it is locally solvable for every $0\le u_0\in L^1(\mathbb G)$ if and only if $p<p^\star(\alpha,\gamma,1)$. In particular, the critical case $p=p^\star$ is solvable for $r>1$ but not for $r=1$, as in the Euclidean case without weight \cite{Celik,Laister1}.
\end{enumerate}
\end{remark}

 The exponent $p^\star$ is dictated by scaling. Let $f(u)=u^p$ with $p>1$. Recall that the sub-Laplacian $\mathcal{L}$ is homogeneous of degree two with respect to dilations $\delta_\lambda$ of $\mathbb G$ (see \cite[p. 63]{BONFIGLIOLI}); that is, $\mathcal L (v\circ\delta_\lambda)=\lambda^{2}(\mathcal Lv)\circ\delta_\lambda$.  For $\alpha\in(0,2)$, the fractional operator $(-\mathcal L)^{\alpha/2}$ admits the Balakrishnan representation (cf. \cite[Section 3]{FOLLAND1})
 \begin{equation}\label{Balakrishnan}
     (-\mathcal L)^{\alpha/2}v
=
\frac{1}{\Gamma\!\left(1-\frac{\alpha}{2}\right)}
\int_0^\infty
t^{-\alpha/2}
(-\mathcal L)e^{t\mathcal L}v\,dt,
 \end{equation}
where $\{e^{t\mathcal L}\}_{t>0}$ is the heat semigroup generated by $\mathcal L$, whenever the integral converges in $L^2(\mathbb{G})$. Thus, using the semigroup scaling identity
$e^{t\mathcal L}(v\circ\delta_\lambda)
=(e^{\lambda^2t\mathcal L}v)\circ\delta_\lambda$,
which follows from the scaling property of the heat kernel (see Subsection \ref{heat semigoups and kernel}), together with the homogeneity of $\mathcal L$ and a change of variables in \eqref{Balakrishnan}, we obtain $(-\mathcal L)^{\alpha/2}(v\circ\delta_\lambda)=\lambda^{\alpha}[(-\mathcal L)^{\alpha/2}v]\circ\delta_\lambda$.
Consequently, if $u$ is a classical solution of \eqref{Eqgeral-1}, then so is
$$
u_\lambda(x,t)=\lambda^{\frac{\alpha-\gamma}{p-1}}\,u(\delta_\lambda x,\lambda^\alpha t),\qquad\lambda>0,
$$
with initial datum $u_{0,\lambda}=\lambda^{\frac{\alpha-\gamma}{p-1}}u_0\circ\delta_\lambda$, whose norm is
$$
\|u_{0,\lambda}\|_{L^r(\mathbb G)}=\lambda^{\frac{\alpha-\gamma}{p-1}-\frac Qr}\|u_0\|_{L^r(\mathbb G)}.
$$ This norm is invariant under the scaling if and only if $p=p^\star$. If $p>p^\star$, letting $\lambda\to\infty$ produces initial data with arbitrarily small $L^r(\mathbb G)$ norms, while the corresponding time intervals $(0,T\lambda^{-\alpha})$ shrink to zero. This suggests that, in the supercritical case, smallness of the initial datum in $L^r(\mathbb G)$ alone may be insufficient to guarantee local solvability, consistent with Theorem~\ref{thm-nonexistence}~$(a)$. Theorem~\ref{thm-local-existence} and Theorem~\ref{thm-nonexistence} $(a)$ show that, for a general non-decreasing $f$, the growth of $f$ at infinity compared with $t^{p^\star}$ is what matters.

 The weight $|x|_{\mathbb G}^{-\gamma}$ is $r$-integrable at infinity if and only if $\gamma>Q/r$ (Remark~\ref{integ-hom-norm}). In this case, a bound of the form $f(t)\le C(1+t^{p^\star})$ suffices, because the constant term produces the function $|x|_{\mathbb G}^{-\gamma}$, whose contribution is controlled in $L^r(\mathbb G)$ (Lemma~\ref{Auxprinc1}). When $\gamma\le Q/r$, this is no longer true, and the source must be small where $u$ is small. The nonexistence result Theorem~\ref{thm-nonexistence} $(b)$ makes this precise: initial data that are small but spread over large sets, of the form $\sigma\chi_{B_\rho}$ with $\sigma\to0$ and $\rho\to\infty$, cannot generate solutions bounded in $L^r(\mathbb G)$ on any time interval if $f(t)$ is much larger than $t^{1-\gamma r/Q}$ near $t=0$. The borderline behaviour $f(t)\approx t^{1-\gamma r/Q}$ is excluded by a different mechanism (Theorem~\ref{thm-nonexistence} $(e)$): a single initial datum in $L^r(\mathbb G)$ decaying like $d(0,x)^{-Q/r}(\log d(0,x))^{-b}$ at infinity produces a source term which is not $r$-integrable at infinity. Since $1-\gamma r/Q<1$, the condition \eqref{hyp-zero} at the origin is less restrictive than the condition $\limsup_{t\to0^+}f(t)/t<\infty$ required in the Euclidean case without weight (Theorem \ref{thm-Laister}).

 On a general Carnot group, the scalar-valued Fourier transform is not available, and the group is not commutative, so all the linear estimates are obtained from the heat kernel bounds \eqref{estimativadokernel}--\eqref{non-gaussian-heatkernel-est}, from the subordination formula and from the dilation structure. The main points of the proofs are the following.
\begin{enumerate}[label=(\roman*)]
\item A weighted smoothing estimate for $e^{-t(-\mathcal L)^{\alpha/2}}(|\cdot|_{\mathbb G}^{-\gamma}\phi)$ (Lemmas~\ref{regularizante3} and \ref{Regularizant4}), proved first for $t=1$ by splitting the weight near and away from the identity, and then for all $t>0$ by a scaling argument based on the dilations $\delta_\lambda$.
\item Since $f$ is merely continuous and non-decreasing, the map $u\mapsto|x|_{\mathbb G}^{-\gamma}f(u)$ is not Lipschitz in general, and the contraction principle cannot be applied. In the spirit of the supersolution method of \cite[Theorem 4.3]{Laister1}, we construct the solution as the limit of a non-decreasing iteration whose iterates are kept in a suitable set by estimating a model nonlinearity $g\ge f$ (Lemma~\ref{monotone-scheme}). The choice of the auxiliary exponents (Lemmas~\ref{choice-eta1} and \ref{choice-eta2}) is delicate; in the regime $\gamma\le Q/r$ it requires an intermediate Lebesgue exponent and an interpolation argument to handle the term $u^q$ with $q<1$. For $r=1$ the weighted smoothing estimates into $L^1(\mathbb G)$ are not available, and we work instead in $L^1(\mathbb G)\cap L^\infty(\mathbb G)$, with the weight $t^{Q/\alpha}$ on the $L^\infty$ norm. The singular weight is then controlled by the interpolation inequality of Lemma~\ref{weighted-L1}, and the integral condition \eqref{hyp-integral} enters through the change of variables $\sigma=Bs^{-Q/\alpha}$, which transforms the time integral of the source into the tail of the integral in \eqref{hyp-integral}.
\item The nonexistence results rely on a lower bound for the action of the semigroup on indicator functions of balls (Lemma~\ref{Lem1-1}). In the Euclidean case this is obtained from explicit computations; here we use balls of the Carnot--Carath\'eodory distance and its length-minimizing curves.
\end{enumerate}

For $\mathbb G=\mathbb R^N$ and $\alpha=2$, the exponent $p^\star$ reduces to $1+r(2-\gamma)/N$ and Theorems~\ref{thm-local-existence} and \ref{thm-nonexistence} are consistent with the Euclidean results of \cite{CASTILLO1}. For $\mathbb G=\mathbb R^N$ and $0<\alpha<2$, Theorems~\ref{thm-local-existence} and \ref{thm-nonexistence} extend to the Hardy weight the fractional results of \cite{KLi}, and to general non-decreasing nonlinearities the results of \cite{HisaSierzega} for $f(u)=u^p$. To the best of our knowledge they are new in this setting. For $r=1$, Corollary~\ref{cor-L1} has the same structure as the $L^1$ characterization of Theorem \ref{thm-Laister} $(ii)$, the exponent $1+2/N$ being replaced by $p^\star(\alpha,\gamma,1)=1+(\alpha-\gamma)/Q$. Note that, because of the weight, the condition near the origin is less restrictive than in Theorem \ref{thm-Laister}. For non-Euclidean Carnot groups, including the Heisenberg group, our results appear to be the first of this type.

 The remainder of the paper is organized as follows. In Section~\ref{section2} we recall the basic facts on Carnot groups, the fractional sub-Laplacian and subordinated semigroups, and we prove the smoothing estimates needed later, including a weighted smoothing estimate for the singular potential $|x|_{\mathbb G}^{-\gamma}$. Theorems~\ref{thm-local-existence} and \ref{thm-uniqueness} are proved in Section~\ref{sec-existence} and Theorem~\ref{thm-nonexistence} in Section~\ref{sec-nonexistence}. Throughout the paper, $C,C_1,C_2,\ldots$ denote positive constants whose values may vary from line to line. For $1\le p\le\infty$, $\|\cdot\|_{L^p(\mathbb G)}$ denotes the norm of $L^p(\mathbb G)$ with respect to the Haar measure of $\mathbb G$.


\section{Preliminaries}\label{section2}

A connected and simply connected Lie group $(\mathbb{G},\circ)$ is called a Carnot group of step $k$ if its Lie algebra $\mathfrak{g}$ admits a stratification
$$
\mathfrak{g} = V_1 \oplus \cdots \oplus V_k,
\qquad
[V_1, V_i] = V_{i+1}, \quad 1 \le i < k,
\qquad [V_1, V_k] = \{0\},
$$
where $[V_1,V_i]$ denotes the linear span of the commutators $[X,Y]$ with $X \in V_1$ and $Y \in V_i$. Let $m_i = \dim V_i$, $h_0 = 0$, $h_i = m_1 + \cdots + m_i$, $N = h_k$ and $m = m_1$. The homogeneous dimension of $\mathbb{G}$ is
\begin{equation}\label{dim-homogenea}
    Q = \sum_{i=1}^k i \, \dim V_i .
\end{equation}
There is a basis $X_1,\ldots,X_N$ of left-invariant vector fields adapted to the stratification, that is, $X_{h_{j-1}+1}, \ldots, X_{h_j}$ is a basis of $V_j$ for each $j$. 
The sub-Laplacian $\mathcal L$ on $\mathbb G$ is the sum-of-squares operator given by $\mathcal{L} = \sum_{i=1}^m X_i^2$, where $X_1,\ldots,X_m$ is a basis of the first layer $V_1$. 
 We shall identify $\mathbb G$ with $\mathfrak g\simeq\mathbb R^N$ through exponential coordinates. Under this identification, the identity element $e$ is represented by the origin $0$, and $X_i(0)=e_i$, where $e_i$, $i=1,\ldots,N$, denotes the canonical basis of $\mathbb R^N$.
The Haar measure of $\mathbb G$ coincides with the Lebesgue measure of $\mathbb{R}^N$, and we write $|E|$ for the measure of a measurable set $E \subset \mathbb{G}$.

The natural dilations of $\mathbb G$ are
$$
\delta_\lambda(x) = (\lambda \xi_1, \ldots, \lambda^k \xi_k),
\qquad x = (\xi_1,\ldots,\xi_k) \in \mathbb{R}^{m_1} \times \cdots \times \mathbb{R}^{m_k},\ \lambda>0,
$$
and they are group automorphisms satisfying $|\delta_\lambda(E)|=\lambda^Q|E|$. A homogeneous norm is a continuous function $|\cdot|_{\mathbb{G}}:\mathbb{G} \to [0,\infty)$ such that $|x|_{\mathbb G}=0$ if and only if $x=0$, $|x^{-1}|_{\mathbb G}=|x|_{\mathbb G}$, and $|\delta_\lambda(x)|_{\mathbb{G}} = \lambda |x|_{\mathbb{G}}$ for $\lambda>0$. Any two homogeneous norms are equivalent (see \cite[Section 5.1]{BONFIGLIOLI}), in particular, all the results of this paper are independent of the choice of $|\cdot|_{\mathbb G}$, up to the values of the constants.

A distinguished homogeneous norm is given by the Carnot--Carath\'eodory distance. A piecewise regular curve $\varsigma:[0,T]\to\mathbb R^N$ is called subunit if
$$
\langle\dot\varsigma(t),\xi\rangle^2 \leq \sum_{j=1}^{m} \langle X_j(\varsigma(t)),\xi\rangle^2,
\qquad \xi\in\mathbb R^N,
$$
for almost every $t\in[0,T]$, and the Carnot--Carath\'eodory distance $d(x,y)$ is the infimum of the lengths $T$ of the subunit curves joining $x$ to $y$. Since $X_1,\dots,X_m$ generate $\mathfrak g$, $d$ is a finite metric by the Chow--Rashevskii connectivity theorem \cite[Theorem 19.1.3]{BONFIGLIOLI}; it is left-invariant and homogeneous, i.e.\ $d(z\circ x,z\circ y)=d(x,y)$ and $d(\delta_\lambda x,\delta_\lambda y)=\lambda d(x,y)$, and any two points can be joined by a length-minimizing subunit curve (see \cite[Chapters 5 and 19]{BONFIGLIOLI}). Consequently, $x\mapsto d(0,x)$ is a homogeneous norm.

 We shall use the following integrability property of powers of homogeneous norms.

\begin{remark}\label{integ-hom-norm}
By \cite[Corollary 1.17]{FOLLAND2}, if a measurable function $f$ satisfies $|f(x)|\leq C|x|_{\mathbb{G}}^{\beta}$, then $f$ is integrable in a neighbourhood of the identity whenever $\beta>-Q$, and integrable at infinity whenever $\beta<-Q$. In particular, if $0<\gamma<Q$ and $\theta_1<Q/\gamma<\theta_2$, then
$$
\chi_{\{|x|_{\mathbb G}<1\}}|x|_{\mathbb G}^{-\gamma}\in L^{\theta_1}(\mathbb G)
\qquad\text{and}\qquad
\chi_{\{|x|_{\mathbb G}\ge1\}}|x|_{\mathbb G}^{-\gamma}\in L^{\theta_2}(\mathbb G).
$$
\end{remark}

\subsection{Heat semigroup and subordinated semigroups}\label{heat semigoups and kernel}

The heat operator $\partial_t - \mathcal{L}$ is hypoelliptic and admits a fundamental solution $(x,t) \mapsto h_t(x)$, which is a $C^{\infty}$ function on $\mathbb G\times(0,\infty)$, called the heat kernel of $\mathbb{G}$. For locally integrable functions $f$, the heat semigroup is given by
\begin{equation}\label{action1}
    [e^{t \mathcal{L}} f](x) = \int_{\mathbb G} h_t(y^{-1} \circ x)\, f(y)\, dy, \qquad t>0.
\end{equation}
The heat kernel is positive, symmetric ($h_t(x)=h_t(x^{-1})$), satisfies $\|h_t\|_{L^1(\mathbb{G})} = 1$ and the scaling property $h_t(x)=\lambda^Q h_{\lambda^2 t}(\delta_\lambda x)$ for $\lambda>0$ (see \cite[Theorem 3.1]{FOLLAND1} and \cite[Chapter IV]{VAROPOULOS}). Moreover, it satisfies the Gaussian bounds
\begin{equation}\label{estimativadokernel}
	c_{\star}t^{-\frac{Q}{2}} \exp \left(  - \frac{C_{\star}|x |_{\mathbb{G}}^2}{t} \right) \leq h_t(x) \leq C_{\star}t^{-\frac{Q}{2}} \exp \left(  - \frac{c_{\star}|x|_{\mathbb{G}}^2}{t} \right),
	\qquad x\in\mathbb G,\ t>0,
\end{equation}
for some constants $c_{\star}, C_{\star} > 0$ (see \cite[Theorems IV.4.2 and IV.4.3]{VAROPOULOS}). By symmetry of the kernel, $\{e^{t \mathcal{L}}\}_{t>0}$ is self-adjoint \cite[Theorem 3.1]{FOLLAND1}.

Fractional powers of $-\mathcal L$ can be defined through the theory of subordinated semigroups (see \cite{Grigor1}). Fix $\alpha\in(0,2)$. There exists a family $\{\eta_t^{\alpha/2}\}_{t>0}$ of nonnegative functions on $(0,\infty)$ such that $e^{-t\lambda^{\alpha/2}}=\int_0^\infty\eta_t^{\alpha/2}(s)e^{-s\lambda}\,ds$ for $\lambda\ge0$, and
\begin{enumerate}[label=(\roman*)]
    \item $\int_0^\infty \eta_t^{\alpha/2}(s) \, ds = 1$;
    \item $\eta_t^{\alpha/2} (s) = t^{-\frac{2}{\alpha}} \eta_1^{\alpha/2}(s t^{-\frac{2}{\alpha}})$;
    \item $\eta_t^{\alpha/2}(s) \leq C t\, s^{-1 - \frac{\alpha}{2}}$ for all $s, t > 0$;
    \item $C_1 t\, s^{-1 - \frac{\alpha}{2}} \leq \eta_t^{\alpha/2}(s) \leq C_2 t\, s^{-1 - \frac{\alpha}{2}}$ for all $s \geq t^{\frac{2}{\alpha}} > 0$;
    \item $\int_0^\infty s^{-\delta} \eta_1^{\alpha/2}(s) \, ds < \infty$ for all $\delta > 0$.
\end{enumerate}
By the spectral calculus, the semigroup generated by $-(-\mathcal L)^{\alpha/2}$ is given by the subordination formula
\begin{equation}\label{subordination-formula-1}
e^{-t(-\mathcal L)^{\frac{\alpha}{2}}}
=
\int_0^\infty
\eta_t^{\alpha/2}(s)\,e^{s\mathcal L}\,ds ,
\end{equation}
and its kernel is
\begin{equation}\label{espec-subor-kernel}
h_t^{\alpha}(x)
=
\int_0^\infty
\eta_t^{\alpha/2}(s)\,h_s(x)\,ds ,
\qquad
\big[ e^{-t(-\mathcal L)^{\frac{\alpha}{2}}} f \big](x)
=
\int_{\mathbb{G}} h_t^\alpha(y^{-1}\circ x)\,f(y)\,dy .
\end{equation}
The kernel $h_t^\alpha$ inherits positivity, symmetry and conservation of mass from $h_t$. For notational convenience, when $\alpha=2$ we write $e^{-t(-\mathcal L)^{\frac{\alpha}{2}}}=e^{t\mathcal L}$ and $h^\alpha_t=h_t$.

We can now state our notion of solution.

\begin{definition}\label{mild-solution}
Let $r\ge1$, $0<\alpha \leq 2$, $T>0$ and $0\le u_0 \in L^r(\mathbb{G})$. A (mild) solution of problem \eqref{Eqgeral-1} on $(0,T)$ is a nonnegative function $u \in L^{\infty}((0,T), L^r(\mathbb{G}))$ such that
\begin{equation}\label{mild-sol}
u(t)= e^{ -t(-\mathcal L)^{\frac{\alpha}{2}} }u_0 + \int_{0}^{t} e^{-(t-s)(-\mathcal L)^{\frac{\alpha}{2}}} \Big(  | \cdot |_{\mathbb{G}}^{- \gamma} \, f(u(s))\Big) ds
\end{equation}
for every $t\in(0,T)$ and almost every $x\in\mathbb{G}$, where the semigroup acts through \eqref{action1} if $\alpha=2$ and through \eqref{espec-subor-kernel} if $0<\alpha<2$. Here $u\in L^{\infty}((0,T), L^r(\mathbb{G}))$ means that $u$ is measurable on $\mathbb G\times(0,T)$ and $\operatorname*{ess\,sup}_{0<t<T}\|u(t)\|_{L^r(\mathbb G)}<\infty$.
\end{definition}

\subsection{Heat kernel estimates and smoothing effects}

The following two-sided estimate for the subordinated heat kernel is the analogue of \eqref{estimativadokernel} for $0<\alpha<2$.

\begin{proposition} \label{Proposition1}
For each $\alpha \in (0,2)$ there exist positive constants $C_1, C_2, c_1, c_2$ such that
\begin{equation}\label{non-gaussian-heatkernel-est}
    \frac{C_1}{t^{Q/\alpha}}
\left(1+\frac{|x|_{\mathbb G}}{c_1\, t^{1/\alpha}} \right )^{-Q-\alpha}
\le
h^\alpha_t(x)
\le
\frac{C_2}{t^{Q/\alpha}} \left(1+ \frac{|x|_{\mathbb G}} {c_2\, t^{1/\alpha} } \right)^{-Q-\alpha},
\qquad x \in \mathbb G,\ t>0.
\end{equation}
\end{proposition}
\begin{proof}
The proof of \cite[Proposition 1.1]{Bui1}, which treats the case $\mathbb{G}=\mathbb{H}^N$, uses only the subordination formula \eqref{espec-subor-kernel}, properties $(i)$--$(v)$ of $\eta_t^{\alpha/2}$ and the Gaussian bounds \eqref{estimativadokernel}; hence it applies verbatim to any Carnot group.
\end{proof}

A consequence of \eqref{estimativadokernel} and \eqref{non-gaussian-heatkernel-est} that we shall use in Section~\ref{sec-nonexistence} is the following: for fixed $0<\alpha\leq 2$ and every $\kappa>0$, there exists $c(\kappa)>0$ such that
\begin{equation}\label{kernel-lower-local}
h^\alpha_t(x)\ge c(\kappa)\,t^{-Q/\alpha}\qquad\text{whenever } |x|_{\mathbb G}\le\kappa\,t^{1/\alpha}.
\end{equation}

The following smoothing estimate for the heat semigroup on Carnot groups was established in \cite[Proposition 2.7]{HIRAYAMA}.
\begin{lemma}\label{smoooth1}
Let $1 \leq p_1 \leq p_2 \leq \infty$. There exists $C=C(p_1,p_2) > 0$ such that
$$
\| e^{t \mathcal{L}} u_0 \|_{L^{p_2}(\mathbb{G})} \leq C\, t^{-\frac{Q}{2} \left( \frac{1}{p_1} - \frac{1}{p_2} \right)} \| u_0 \|_{L^{p_1}(\mathbb{G})}, \qquad t > 0,\ u_0 \in L^{p_1}(\mathbb{G}).
$$
\end{lemma}

By subordination, we obtain the corresponding estimate for $0<\alpha<2$.
\begin{lemma} \label{Regularizant2}
Let $1 \leq p_1 \leq p_2 \leq \infty$ and $0<\alpha<2$. There exists $C > 0$ (independent of $t$) such that
$$
\| e^{-t(-\mathcal L)^{\frac{\alpha}{2}}} u_0 \|_{L^{p_2}(\mathbb{G})} \leq C\, t^{-\frac{Q}{\alpha} \left( \frac{1}{p_1} - \frac{1}{p_2} \right)} \| u_0 \|_{L^{p_1}(\mathbb{G})}, \qquad t > 0,\ u_0 \in L^{p_1}(\mathbb{G}).
$$
\end{lemma}
\begin{proof}
If $p_1=p_2$, the result follows from \eqref{subordination-formula-1}, Lemma~\ref{smoooth1} and property $(i)$ of $\eta_t^{\alpha/2}$. If $p_1<p_2$, set $\delta=\frac{Q}{2}(\frac{1}{p_1}-\frac{1}{p_2})>0$. By \eqref{subordination-formula-1}, Lemma~\ref{smoooth1}, property $(ii)$ and the change of variables $s=t^{2/\alpha}\sigma$,
\begin{align*}
   \| e^{-t(-\mathcal L)^{\frac{\alpha}{2}}} u_0 \|_{L^{p_2}(\mathbb{G})}
   &\leq \int_0^{\infty} \eta_t^{\alpha/2}(s) \, \|e^{s\mathcal L} u_0 \|_{L^{p_2}(\mathbb{G})} \, ds
   \\
   &\le C\|u_0\|_{L^{p_1}(\mathbb{G})}\, t^{-\frac{2}{\alpha}}\int_0^{\infty} \eta_1^{\alpha/2}(st^{-\frac{2}{\alpha}}) \, s^{-\delta} \, ds \\
&= C \, t^{-\frac{2\delta}{\alpha}} \, \|u_0\|_{L^{p_1}(\mathbb{G})}
\int_0^{\infty} \eta_1^{\alpha/2}(\sigma) \, \sigma^{-\delta} \, d\sigma ,
\end{align*}
and the last integral is finite by property $(v)$. Since $2\delta/\alpha=\frac{Q}{\alpha}(\frac{1}{p_1}-\frac{1}{p_2})$, the proof is complete.
\end{proof}

To deal with the singular potential we use dilations. Let $D_\lambda\phi(x)=\phi(\delta_\lambda x)$, $\lambda>0$. Since the exponential map is a global diffeomorphism, the Schwartz space $\mathcal S(\mathbb G)$ and the space of tempered distributions $\mathcal S'(\mathbb G)$ are defined through exponential coordinates (see \cite[Chapter 1]{FOLLAND2}), and $D_\lambda$ extends to $\mathcal S'(\mathbb G)$ by duality,
\begin{equation}\label{duall}
    \langle D_\lambda T,\phi\rangle
=
\lambda^{-Q}\langle T,D_{1/\lambda}\phi\rangle,
\qquad
T\in\mathcal{S}'(\mathbb{G}),
\ \phi\in\mathcal{S}(\mathbb{G}).
\end{equation}

\begin{lemma}\label{dilation-properties}
For $\lambda>0$, the operator $D_\lambda$ satisfies:
\begin{enumerate}[label=(\roman*)]
    \item $D_\lambda( e^{\lambda^2 t \mathcal{L}} \phi) = e^{t \mathcal{L}} (D_\lambda \phi)$ for all $\phi \in \mathcal{S}'(\mathbb{G})$ and $t > 0$;
    \item $D_\lambda D_{1/\lambda}  \psi =  \psi$ for all $\psi \in \mathcal{S}'(\mathbb{G})$;
    \item $\|D_\lambda \psi \|_{L^r(\mathbb{G})} = \lambda^{-Q/r} \|\psi \|_{L^r(\mathbb{G})}$ for all $\psi  \in L^r(\mathbb{G})$, $1\le r\le\infty$;
    \item $D_\lambda(  \psi \phi ) =  (D_\lambda \psi)( D_\lambda \phi)$ for all measurable $\psi, \phi$;
    \item $D_\lambda(| \cdot|_{\mathbb{G}}^{-\gamma}) = \lambda^{-\gamma} | \cdot|_{\mathbb{G}}^{-\gamma}$ for all $\gamma > 0$.
\end{enumerate}
\end{lemma}
\begin{proof}
Properties $(ii)$--$(v)$ are immediate. For $(i)$, let $\phi \in \mathcal{S}(\mathbb{G})$. Using the change of variables $y = \delta_\lambda z$, the identity $(\delta_\lambda z)^{-1}\circ\delta_\lambda x=\delta_\lambda(z^{-1}\circ x)$ and the scaling property of $h_t$, we obtain
\begin{align*}
D_\lambda( e^{\lambda^2 t \mathcal{L}} \phi)(x)
&= \int_{\mathbb{G}} \phi(y)\, h_{\lambda^2 t}(y^{-1} \circ  \delta_\lambda x) \, dy
= \int_{\mathbb{G}} (D_\lambda \phi)(z) \,\lambda^Q h_{\lambda^2 t}(\delta_\lambda(z^{-1} \circ x)) \, dz\\
&= e^{t \mathcal{L}} (D_\lambda \phi)(x).
\end{align*}
By the self-adjointness of the heat semigroup and \eqref{duall}, this identity extends to $\phi\in\mathcal S'(\mathbb G)$.
\end{proof}

The next lemma is a weighted smoothing estimate for the singular potential.

\begin{lemma}\label{regularizante3}
Let $0<\gamma<Q$ and let $p_1,p_2\in(1,\infty]$ satisfy
\begin{equation}\label{conreg3-1}
\frac{1}{p_2}<\frac{\gamma}{Q}+\frac{1}{p_1}<1.
\end{equation}
There exists $C=C(Q,\gamma,p_1,p_2)>0$ such that
\begin{equation}\label{est-reg-1}
\|e^{t \mathcal{L}}(| \cdot|_{\mathbb{G}}^{-\gamma}u_0)\|_{L^{p_2}(\mathbb{G})} \le C\, t^{-\frac{Q}{2}\left(\frac{1}{p_1} - \frac{1}{p_2}\right) - \frac{\gamma}{2}} \|u_0\|_{L^{p_1}(\mathbb{G})},
\qquad t>0,\ u_0\in L^{p_1}(\mathbb G).
\end{equation}
\end{lemma}

\begin{proof}
Set $m=Q/\gamma>1$. By \eqref{conreg3-1} we can choose $\delta>0$ and $0<\varepsilon<m$ so small that
$$
\frac{1}{p_2} < \frac{1}{m+\delta} + \frac{1}{p_1} <  \frac{1}{m-\varepsilon} + \frac{1}{p_1} < 1.
$$
Write $| \cdot|_{\mathbb{G}}^{-\gamma} = \psi_1 + \psi_2$ with $\psi_1 = \chi_{\{| \cdot|_{\mathbb{G}} < 1\}} | \cdot|_{\mathbb{G}} ^{-\gamma}$ and $\psi_2 = \chi_{\{| \cdot|_{\mathbb{G}} \ge 1\}} | \cdot|_{\mathbb{G}}^{-\gamma}$. By Remark~\ref{integ-hom-norm}, $\psi_1 \in L^{m-\varepsilon}(\mathbb{G})$ and $\psi_2 \in L^{m+\delta}(\mathbb{G})$. Let $\frac{1}{r_1} = \frac{1}{m-\varepsilon} + \frac{1}{p_1}$ and $\frac{1}{r_2} = \frac{1}{m+\delta} + \frac{1}{p_1}$, so that $1<r_1,r_2\le p_2$. By H\"older's inequality and Lemma~\ref{smoooth1},
\begin{align}
\|e^{\mathcal{L}}(| \cdot|_{\mathbb{G}}^{-\gamma} u_0)\|_{L^{p_2}(\mathbb{G})}
&\le C\|\psi_1 u_0\|_{L^{r_1}(\mathbb{G})} + C\|\psi_2 u_0\|_{L^{r_2}(\mathbb{G})} \notag\\
&\le C\big(\|\psi_1\|_{L^{m-\varepsilon}(\mathbb{G})} + \|\psi_2\|_{L^{m+\delta}(\mathbb{G})}\big)\|u_0\|_{L^{p_1}(\mathbb{G})}. \label{eq:bound_t1}
\end{align}
This is \eqref{est-reg-1} for $t=1$. For general $t>0$, let $\lambda=\sqrt t$ and $w = D_{\lambda}u_0$. By Lemma~\ref{dilation-properties} $(i)$--$(ii)$, $e^{\mathcal L}\phi=D_\lambda e^{t\mathcal L}D_{1/\lambda}\phi$; applying this with $\phi=|\cdot|_{\mathbb G}^{-\gamma}w$ and using \eqref{eq:bound_t1} with $w$ in place of $u_0$, together with Lemma~\ref{dilation-properties} $(iii)$--$(v)$, we get
\begin{align*}
\lambda^{-\frac{Q}{p_2}}\,\lambda^{\gamma}\, \|e^{t \mathcal{L}}  (| \cdot|_{\mathbb{G}}^{-\gamma} u_0)\|_{L^{p_2}(\mathbb{G})}
&=\|D_{\lambda} e^{t \mathcal{L}} D_{1/\lambda} (| \cdot|_{\mathbb{G}}^{-\gamma} w)\|_{L^{p_2}(\mathbb{G})}\\
&\le C \|w\|_{L^{p_1}(\mathbb{G})} = C \lambda^{-\frac{Q}{p_1}} \|u_0\|_{L^{p_1}(\mathbb{G})},
\end{align*}
which is \eqref{est-reg-1}.
\end{proof}

\begin{lemma} \label{Regularizant4}
Let $0<\gamma<Q$, $0<\alpha< 2$ and let $p_1,p_2\in(1,\infty]$ satisfy \eqref{conreg3-1}. There exists $C>0$ (independent of $t$) such that
\begin{equation}\label{est-reg-2}
\|e^{-t(-\mathcal L)^{\frac{\alpha}{2}}} (| \cdot|_{\mathbb{G}}^{-\gamma}u_0)\|_{L^{p_2}(\mathbb{G})} \le C\, t^{-\frac{Q}{\alpha}\left(\frac{1}{p_1} - \frac{1}{p_2}\right) - \frac{\gamma}{\alpha}} \|u_0\|_{L^{p_1}(\mathbb{G})}, \qquad t > 0,\ u_0\in L^{p_1}(\mathbb G).
\end{equation}
\end{lemma}
\begin{proof}
Let $\delta=\frac{Q}{2}(\frac{1}{p_1}-\frac{1}{p_2})+\frac{\gamma}{2}$, which is positive by \eqref{conreg3-1}. Arguing as in the proof of Lemma~\ref{Regularizant2}, now with \eqref{est-reg-1} in place of Lemma~\ref{smoooth1}, we obtain
$$
\|e^{-t(-\mathcal L)^{\frac{\alpha}{2}}} (| \cdot|_{\mathbb{G}}^{-\gamma}u_0) \|_{L^{p_2}(\mathbb{G})}
\le C \, t^{-\frac{2\delta}{\alpha}} \|u_0\|_{L^{p_1}(\mathbb{G})}  \int_0^{\infty} \eta_1^{\alpha/2}(\sigma) \, \sigma^{-\delta} \, d\sigma ,
$$
and the result follows from property $(v)$ of $\eta_1^{\alpha/2}$.
\end{proof}

\section{Local existence: proof of Theorem~\ref{thm-local-existence}}\label{sec-existence}

Throughout this section, whenever Lemma~\ref{Regularizant2} (resp.\ Lemma~\ref{Regularizant4}) is invoked, it must be replaced by Lemma~\ref{smoooth1} (resp.\ Lemma~\ref{regularizante3}) in the case $\alpha=2$. We recall that the kernels $h_t$ and $h_t^\alpha$ are positive, so that $e^{-t(-\mathcal L)^{\frac{\alpha}{2}}}$ is order preserving: $0\le \phi\le\psi$ implies $0\le e^{-t(-\mathcal L)^{\frac{\alpha}{2}}}\phi\le e^{-t(-\mathcal L)^{\frac{\alpha}{2}}}\psi$.

\subsection{A monotone iteration scheme}

Let $r\ge1$, $u_0\in L^r(\mathbb G)$, $u_0\ge0$, and $T>0$. For a measurable function $v:\mathbb G\times(0,T)\to[0,\infty]$ and a continuous non-decreasing function $h:[0,\infty)\to[0,\infty)$ (extended by $h(\infty)=\lim_{t\to\infty}h(t)$), we set
\begin{equation}\label{def-Phi-h}
\Phi_h(v)(t)= e^{-t(-\mathcal L)^{\frac{\alpha}{2}}}u_0+\int_0^t e^{-(t-\sigma)(-\mathcal L)^{\frac{\alpha}{2}}}\Big(|\cdot|_{\mathbb G}^{-\gamma}\,h(v(\sigma))\Big)\,d\sigma ,\qquad t\in(0,T).
\end{equation}
Since all the integrands are nonnegative, $\Phi_h(v)$ is a well-defined measurable function with values in $[0,\infty]$ (by Tonelli's theorem).

\begin{lemma}\label{monotone-scheme}
Let $f,g:[0,\infty)\to[0,\infty)$ be continuous non-decreasing functions with $f\le g$, let $0\le u_0\in L^r(\mathbb G)$, $r\ge1$, and let $\mathcal K$ be a set of measurable functions $v:\mathbb G\times(0,T)\to[0,\infty]$ with the following properties:
\begin{enumerate}[label=(K\arabic*)]
\item if $v\in\mathcal K$ and $w$ is measurable with $0\le w\le v$, then $w\in\mathcal K$;
\item if $v_k\in\mathcal K$ and $v_k\uparrow v$ pointwise in $\mathbb G\times(0,T)$, then $v\in\mathcal K$;
\item $\sup_{0<t<T}\|v(t)\|_{L^r(\mathbb G)}<\infty$ for every $v\in\mathcal K$.
\end{enumerate}
Assume that
$$
\Big[t\mapsto e^{-t(-\mathcal L)^{\frac{\alpha}{2}}}u_0\Big]\in\mathcal K
\qquad\text{and}\qquad
\Phi_g(\mathcal K)\subset\mathcal K .
$$
Then there exists $u\in\mathcal K$ such that $u=\Phi_f(u)$. In particular, $u$ is a nonnegative solution of problem \eqref{Eqgeral-1} on $(0,T)$ in the sense of Definition~\ref{mild-solution}.
\end{lemma}

\begin{proof}
If $0\le v\le w$, then $f(v)\le f(w)\le g(w)$, and the positivity of the kernel yields $\Phi_f(v)\le\Phi_f(w)\le\Phi_g(w)$. Thus $\Phi_f$ is order preserving and, by $(K1)$, $\Phi_f(\mathcal K)\subset\mathcal K$.

Define $u^{(0)}(t)=e^{-t(-\mathcal L)^{\frac{\alpha}{2}}}u_0$ and $u^{(k+1)}=\Phi_f(u^{(k)})$, $k\ge0$. By assumption $u^{(0)}\in\mathcal K$, and hence $u^{(k)}\in\mathcal K$ for every $k$. Moreover, since $f\ge0$, we have $u^{(1)}=\Phi_f(u^{(0)})\ge u^{(0)}$; if $u^{(k)}\ge u^{(k-1)}$, then $u^{(k+1)}=\Phi_f(u^{(k)})\ge\Phi_f(u^{(k-1)})=u^{(k)}$. Thus $\{u^{(k)}\}_{k\geq 0}$ is non-decreasing and we may define
$$
u(x,t)=\lim_{k\to\infty}u^{(k)}(x,t)\in[0,\infty].
$$
By $(K2)$, $u\in\mathcal K$, and by $(K3)$, $\sup_{0<t<T}\|u(t)\|_{L^r(\mathbb G)}<\infty$; in particular, $u$ is finite a.e.\ and $u\in L^\infty((0,T),L^r(\mathbb G))$. Since $f$ is continuous and non-decreasing, $f(u^{(k)})\uparrow f(u)$ in $\mathbb G\times(0,T)$. Writing the semigroup as an integral operator with the positive kernel $h^\alpha_{t-\sigma}(y^{-1}\circ x)$, the monotone convergence theorem in the variables $(y,\sigma)$ allows us to pass to the limit in $u^{(k+1)}=\Phi_f(u^{(k)})$, which gives $u=\Phi_f(u)$, i.e., $u$ satisfies \eqref{mild-sol} for every $t\in(0,T)$ and a.e. $x\in\mathbb G$.
\end{proof}

We shall apply Lemma~\ref{monotone-scheme} to two families of sets. For $1<r<\eta<\infty$, $A,B>0$ and $\beta>0$, let
\begin{equation}\label{def-K}
\mathcal K=\mathcal K_T(A,B)=\Big\{v\ge0\ \text{measurable}:\ \|v(t)\|_{L^r (\mathbb G)}\le A,\ t^{\beta}\|v(t)\|_{L^\eta (\mathbb G)}\le B,\ 0<t<T\Big\},
\end{equation}
and, for $r=1$ and $A,B>0$,
\begin{equation}\label{def-K1}
\begin{aligned}
\mathcal K^1=\mathcal K^1_T(A,B)=\Big\{v\ge0\ \text{measurable}:\ &\|v(t)\|_{L^1 (\mathbb G)}\le A\ \text{ and }\\
&t^{Q/\alpha}\|v(t)\|_{L^\infty (\mathbb G)}\le B\ \text{ for } 0<t<T\Big\}.
\end{aligned}
\end{equation}
Both sets satisfy $(K1)$ and $(K3)$ trivially, and $(K2)$ by the monotone convergence theorem, since $\|v_k(t)\|_{L^p(\mathbb G)}\uparrow\|v(t)\|_{L^p(\mathbb G)}$ for every $t\in(0,T)$ and $1\le p\le\infty$ whenever $0\le v_k\uparrow v$.

\subsection{Auxiliary estimates}

\begin{lemma} \label{Auxprinc1}
Let $0 < \gamma < Q$ and $0<\alpha\leq 2$. Assume that $q,\,\theta_1$, and $\theta_2$ satisfy
\begin{equation}\label{hip-aux1}
    1< \theta_1 < \frac{Q}{\gamma} <  \theta_2 \leq q < \infty.
\end{equation}
Then there exists a constant $C > 0$ such that
$$
\| e^{-t(-\mathcal L)^{\frac{\alpha}{2}}} | \cdot |_{\mathbb{G}}^{-\gamma} \|_{L^q(\mathbb{G})} \leq C\, \left[ t^{-\frac{Q}{\alpha} \left( \frac{1}{\theta_1} - \frac{1}{q} \right)} + t^{-\frac{Q}{\alpha} \left( \frac{1}{\theta_2} - \frac{1}{q} \right)} \right], \quad t > 0.
$$
\end{lemma}
\begin{proof} Split
    $| \cdot|_{\mathbb{G}}^{-\gamma} = \psi_1 + \psi_2$, where $\psi_1 = \chi_{\{| \cdot|_{\mathbb{G}} < 1\}} | \cdot|_{\mathbb{G}} ^{-\gamma}$ and $\psi_2 = \chi_{\{| \cdot|_{\mathbb{G}} \ge 1\}} | \cdot|_{\mathbb{G}}^{-\gamma}$. In view of \eqref{hip-aux1}, we have $-\gamma \,  \theta_1>-Q$ and $-\gamma \,  \theta_2<-Q$. It follows from Remark~\ref{integ-hom-norm} that  $\psi_1 \in L^{\theta_1}(\mathbb{G})$ and $\psi_2 \in L^{\theta_2}(\mathbb{G})$. By \eqref{hip-aux1}, we may apply the smoothing effect of Lemma~\ref{Regularizant2}, obtaining
    \begin{align*}
\|e^{-t(-\mathcal L)^{\frac{\alpha}{2}}} | \cdot |_{\mathbb{G}}^{-\gamma}\|_{L^{q}(\mathbb{G})} &\le \|e^{-t(-\mathcal L)^{\frac{\alpha}{2}}} \psi_1\|_{L^{q}(\mathbb{G})} + \|e^{-t(-\mathcal L)^{\frac{\alpha}{2}}}  \psi_2 \|_{L^{q}(\mathbb{G})} \\
&\le C t^{-\frac{Q}{\alpha} \left( \frac{1}{\theta_1} - \frac{1}{q} \right)}\|\psi_1\|_{L^{\theta_1}(\mathbb{G})} + Ct^{-\frac{Q}{\alpha} \left( \frac{1}{\theta_2} - \frac{1}{q} \right)}\|\psi_2\|_{L^{\theta_2}(\mathbb{G})}.
\end{align*}
This completes the proof.
\end{proof}

\begin{lemma} \label{Auxprinc2}
Let $u_0 \in L^r(\mathbb G)$, $1\le r<\infty$, and $r<\eta \leq \infty $. Then
$$\lim_{t \to 0^+} t^{\beta}\|e^{ -t(-\mathcal L)^{\frac{\alpha}{2}} }\,(u_0)\|_{L^\eta(\mathbb G)} = 0,$$
where $\textstyle\beta=\frac{Q}{\alpha}\left(\frac1r-\frac1\eta\right)>0$.
\end{lemma}
\begin{proof} Since $\mathbb{G}$ is a locally compact Hausdorff space endowed with a Radon Haar measure, $C_c(\mathbb G)$ is dense in $L^r(\mathbb G)$, $1\leq r< \infty$ (see, e.g., \cite[Proposition 7.9]{FOLLAND3}). Let $u^{(n)}_0 \in C_c(\mathbb G)$ with $u^{(n)}_0 \to u_0$ in $L^r(\mathbb G)$ as $n \to \infty$.
Then
\begin{align*}
    t^{\beta}\|e^{ -t(-\mathcal L)^{\frac{\alpha}{2}} }\,(u_0)\|_{L^\eta(\mathbb G)} &\leq
    t^{\beta}\|e^{ -t(-\mathcal L)^{\frac{\alpha}{2}} }\,(u_0 - u^{(n)}_0)\|_{L^\eta(\mathbb G)}
    +
    t^{\beta}\|e^{ -t(-\mathcal L)^{\frac{\alpha}{2}} }\,(u^{(n)}_0)\|_{L^\eta(\mathbb G)} \\
    \noalign{\medskip}
    &\leq C\|u_0-u^{(n)}_0\|_{L^r(\mathbb G)} + Ct^{\beta}\|u^{(n)}_0\|_{L^\eta(\mathbb G)},
\end{align*}
where we apply Lemma  \ref{Regularizant2} to the first term with $p_2 = \eta$ and $p_1 = r$,
and to the second term with $p_1=p_2=\eta$.
Given $\varepsilon>0$, choose $n$ so large that $\|u_0-u^{(n)}_0\|_{L^r(\mathbb G)} < \varepsilon/(2C)$, and then $T>0$ so small that $Ct^{\beta}\|u^{(n)}_0\|_{L^\eta(\mathbb G)} < \varepsilon/2$ for all $t \in (0,T)$. Then
$t^{\beta}\|e^{ -t(-\mathcal L)^{\frac{\alpha}{2}} }\,(u_0)\|_{L^\eta(\mathbb G)} <\varepsilon$ for $t \in (0,T)$.
\end{proof}

\subsection{Choice of the exponents}

\begin{lemma}\label{choice-eta1} Let $1 < r <\infty$. Assume that $0< \alpha \leq 2$, $Q/r < \gamma < \min\{\alpha, Q\}$ and
\begin{equation}\label{critico-lemma1}
    p^{\star} := p^{\star}(\alpha, \gamma, r) = 1+ \frac{r(\alpha - \gamma)}{Q} .
\end{equation}
Then there exist $1<\eta<\infty$ and $\theta_1, \,\theta_2>1$ such that
\begin{enumerate}[label=(\roman*)]
\item $\frac{\eta}{p^{\star}}>1;$
\item $1< \theta_1< \frac{Q}{\gamma} <\theta_2<r < \eta <\infty$;
    \item $1 - \frac{Q}{\alpha}\Big(\frac{1}{\theta_1}-\frac{1}{\eta}\Big) >0$ and $1 - \frac{Q}{\alpha}\Big(\frac{1}{\theta_2}-\frac{1}{\eta}\Big) >0$;
    \item $1 - \frac{Q}{\alpha}\Big(\frac{1}{\theta_1}-\frac{1}{r}\Big) >0$ and $1 - \frac{Q}{\alpha}\Big(\frac{1}{\theta_2}-\frac{1}{r}\Big) >0$;
    \item $0< \frac{1}{\eta} < \frac{1}{r} < \frac{\gamma}{Q} + \frac{p^{\star}}{\eta} <1;$
    \item $p^{\star} \beta<1$, where $\beta=\frac{Q}{\alpha}\left(\frac1r-\frac1\eta\right)>0$;
    \item $\begin{aligned}[t]
        \textstyle 1-\frac{Q}{\alpha}\Big(\frac{p^{\star}}{\eta}-\frac{1}{r}\Big) - \frac{\gamma}{\alpha}-\beta p^{\star} &\textstyle= 1-\frac{Q}{\alpha}\Big(\frac{p^{\star}}{\eta}- \frac{1}{\eta}\Big)-\frac{\gamma}{\alpha}-\beta (p^{\star}-1) \\
        \noalign{\medskip}
        &\textstyle=1-\frac{Q}{\alpha}\Big(\frac{p^{\star}-1}{r}\Big)-\frac{\gamma}{\alpha}= 0,
    \end{aligned}$\\
    where $\beta>0$ is defined in item $(vi)$;
    \item $1-\frac{Q}{\alpha}\Big(\frac{p^{\star}}{\eta}- \frac{1}{r}\Big)-\frac{\gamma}{\alpha}>0$;
    \item $1-\frac{Q}{\alpha}\Big(\frac{p^{\star}}{\eta}- \frac{1}{\eta}\Big)-\frac{\gamma}{\alpha}>0$.
\end{enumerate}
\end{lemma}

\begin{proof} First, note that, since $\gamma<\min\{\alpha, Q\}$, we can choose $\theta_1>1$ such that
\begin{equation}\label{hlemma110}
     \max\left\{1,\,\frac{p^{\star}Q}{Q+p^{\star}\alpha},\, \frac{rQ}{Q+r\alpha}, \, \frac{p^{\star}Q}{Q+p^{\star}\alpha-\gamma} \right \}
     < \theta_1<\frac{Q}{\gamma}.
\end{equation}
Since $Q/r<\gamma$, we can choose $\theta_2>1$ such that $Q/\gamma<\theta_2<r$. Finally, we choose $\eta > 1$ such that
\begin{equation}\label{hlemma111}
     \max\left\{\frac{1}{\theta_1}-\frac{\alpha}{Q},\, \frac{1}{p^{\star}} \left( \frac{1}{r}-\frac{\gamma}{Q} \right), \, \frac{1}{r}-\frac{\alpha}{p^{\star}Q} \right \} 
     < \frac{1}{\eta} < \min\left\{\frac{1}{p^{\star}},\, \frac{1}{r} ,\, \frac{1}{p^{\star}} \left( 1 - \frac{\gamma}{Q} \right)\right\}.
\end{equation}
Observe that the inequality $1/\theta_1 - \alpha/Q\;<\;
\min\{\,1/p^{\star},\; 1/r \,, 1/p^{\star}(1-\gamma/Q)\}$ in \eqref{hlemma111} follows from \eqref{hlemma110}, while the other inequalities follow from the facts that $p^{\star}>1$, $r>1$, and $\gamma>0$. The less immediate inequalities are $1/r-\alpha/(p^{\star}Q)< \min\{\,1/p^{\star}, \,1/p^{\star}(1-\gamma/Q)\}$.  Let us show how to obtain them. First, $1/r-\alpha/(p^{\star}Q)<1/p^{\star}$ if and only if $p^{\star}<r(1+\alpha/Q)$, which follows from
\begin{equation*}
    p^{\star} - r\left(1+\frac{\alpha}{Q}\right) = 1-r - \frac{r\gamma}{Q}<0. \quad\mbox{($p^{\star}$ as given in \eqref{critico-lemma1})}
\end{equation*}
On the other hand, $1/r-\alpha/(p^{\star}Q)<1/p^{\star}(1-\gamma/Q)$ if and only if $p^{\star}<r(1+[\alpha-\gamma]/Q)$, which follows from
\begin{equation*}
    p^{\star} - r\left(1+\frac{\alpha-\gamma}{Q}\right)=1-r <0.
\end{equation*}
Items $(i)$--$(vi)$ are automatically satisfied by the choice of $\theta_1, \, \theta_2,\, \eta$. Item $(vii)$ follows from \eqref{critico-lemma1}, while items $(viii)$ and $(ix)$ follow from $(vi)$ and $(vii)$.
\end{proof}

For $\gamma\le Q/r$ the restriction of the singular weight to $\{|x|_{\mathbb G}\ge1\}$ no longer belongs to $L^{\theta}(\mathbb G)$ for any $\theta\le r$, and the exponents must be chosen differently. Note that when $\gamma\le Q/r$ we have $0\le 1-\gamma r/Q<1$.

\begin{lemma}\label{choice-eta2}
Let $1<r<\infty$, $0<\alpha\le2$, $0<\gamma<\min\{\alpha,Q\}$ with $\gamma\le Q/r$, let $p^{\star}$ be given by \eqref{critico-lemma1}, and let
$$
1-\frac{\gamma r}{Q}<q\le 1 .
$$
Then there exist $\eta$ and $s$ with $r<s<\eta<\infty$ such that
\begin{enumerate}[label=(\alph*)]
\item $\eta>p^{\star}$;
\item $\frac1\eta<\frac1r<\frac{\gamma}{Q}+\frac{p^{\star}}{\eta}<1$;
\item $\frac1\eta<\frac{\gamma}{Q}+\frac{q}{\eta}$;
\item $\frac1r<\frac{\gamma}{Q}+\frac{q}{s}<1$.
\end{enumerate}
Moreover, let $\beta=\frac{Q}{\alpha}\big(\frac1r-\frac1\eta\big)>0$, let $\lambda\in(0,1)$ be defined by $\frac1s=\frac{1-\lambda}{r}+\frac{\lambda}{\eta}$. 
Then
\begin{enumerate}[label=(\alph*)]\setcounter{enumi}{4}
\item $\begin{aligned}[t]
   &  \textstyle \frac{Q}{\alpha}\Big(\frac{p^{\star}}{\eta}-\frac1r\Big)+\frac{\gamma}{\alpha}+\beta p^{\star}= \frac{Q}{\alpha} \,\left(\frac{p^{\star}-1}{\eta} \right)+\frac{\gamma}{\alpha}+\beta(p^{\star}-1)=1,\\
     &  \textstyle \frac{Q}{\alpha}\Big(\frac{q}{s}-\frac1r\Big)+\frac{\gamma}{\alpha} +q\beta\lambda= \frac{Q}{\alpha}\, \left(\frac{q-1}{\eta}\right)+\frac{\gamma}{\alpha} -\beta(1-q)= \frac{Q}{\alpha}\, \left(\frac{q-1}{r} \right)+\frac{\gamma}{\alpha};
\end{aligned}$
\item $
\begin{aligned}[t]
   &  \textstyle 0< \frac{Q}{\alpha}\, \left(\frac{q-1}{r} \right)+\frac{\gamma}{\alpha}<1, \,\, 0< \frac{Q}{\alpha}\Big(\frac{p^{\star}}{\eta}-\frac1r\Big)+\frac{\gamma}{\alpha}<1, \,\, \frac{Q}{\alpha} \,\left(\frac{p^{\star}-1}{\eta} \right)+\frac{\gamma}{\alpha}<1,\\
    &  \textstyle 0<\frac{Q}{\alpha}\Big(\frac{q}{s}-\frac1r\Big)+\frac{\gamma}{\alpha}<1, \,\, \mbox{and }\, \frac{Q}{\alpha}\, \left(\frac{q-1}{\eta}\right)+\frac{\gamma}{\alpha} <1;
\end{aligned}
$
\item $ \textstyle 0<q\beta\le p^{\star}\beta<1$ and $\textstyle 0<q\beta\lambda<1$.
\end{enumerate}
\end{lemma}
\begin{proof}
Since $\gamma\le Q/r$, we have $\frac1r-\frac{\gamma}{Q}\ge0$. We choose $\eta$ such that
\begin{equation}\label{choice-eta-ii}
\frac{1}{p^{\star}}\Big(\frac1r-\frac{\gamma}{Q}\Big)<\frac1\eta<\min\Big\{\frac1r,\ \frac{1}{p^{\star}}\Big(1-\frac{\gamma}{Q}\Big),\ \frac{\gamma}{Q(1-q)}\Big\},
\end{equation}
where the last term in the minimum is omitted if $q=1$ (if $\gamma=Q/r$, the left-hand side vanishes and we simply require $1/\eta>0$). This choice is possible: the left-hand side is smaller than $1/r$ because $p^{\star}>1$ and $\gamma>0$; it is smaller than $\frac{1}{p^\star}(1-\frac{\gamma}{Q})$ because $r>1$; and, when $q<1$, using $1-q<\gamma r/Q$,
$$
\Big(\frac1r-\frac{\gamma}{Q}\Big)(1-q)\le\frac{1-q}{r}<\frac{\gamma}{Q}<p^{\star}\frac{\gamma}{Q},
$$
which shows that it is smaller than $\frac{\gamma}{Q(1-q)}$. Now $(a)$ follows from $\frac1\eta<\frac{1}{p^\star}(1-\frac{\gamma}{Q})<\frac{1}{p^{\star}}$; $(b)$ follows from \eqref{choice-eta-ii}, since $\frac{\gamma}{Q}+\frac{p^\star}{\eta}>\frac1r$ is equivalent to the left inequality in \eqref{choice-eta-ii} and $\frac{\gamma}{Q}+\frac{p^\star}{\eta}<1$ is equivalent to $\frac1\eta<\frac{1}{p^\star}(1-\frac{\gamma}{Q})$; and $(c)$ is equivalent to $\frac{1-q}{\eta}<\frac{\gamma}{Q}$.

Next, set $A=\frac1q\big(\frac1r-\frac{\gamma}{Q}\big)$ and $B=\frac1q\big(1-\frac{\gamma}{Q}\big)$. We have $A<\frac1r$, since this is equivalent to $q>1-\frac{\gamma r}{Q}$; $A<B$, since $r>1$; $\frac1\eta<\frac1r$; and $\frac1\eta<\frac{1}{p^\star}(1-\frac{\gamma}{Q})<B$, since $q\le1<p^\star$. Hence we may choose $s$ with
$$
\max\Big\{A,\frac1\eta\Big\}<\frac1s<\min\Big\{B,\frac1r\Big\},
$$
so that $r<s<\eta$, and $(d)$ holds because $\frac1s>A$ and $\frac1s<B$ are equivalent to the left and right inequalities in $(d)$, respectively.

The identities in $(e)$ are direct computations using \eqref{critico-lemma1}, that is, $\frac{Q}{\alpha} \left(\frac{p^\star-1}{r} \right)=\frac{\alpha-\gamma}{\alpha}$, and $\beta\lambda=\frac{Q}{\alpha}\big(\frac1r-\frac1s\big)$. For instance,
\begin{align*}
\frac{Q}{\alpha}\Big(\frac{q}{s}-\frac1r\Big)+\frac{\gamma}{\alpha}+q\beta\lambda&=\frac{Q}{\alpha}\Big(\frac qs-\frac1r+\frac qr-\frac qs\Big)+\frac{\gamma}{\alpha}=\frac{Q}{\alpha}\, \left(\frac{q-1}{r} \right)+\frac{\gamma}{\alpha},\\
\frac{Q}{\alpha}\, \left(\frac{q-1}{\eta}\right)+\frac{\gamma}{\alpha}-\beta(1-q)&=\frac{\gamma}{\alpha}-\frac{Q}{\alpha}(1-q)\Big(\frac1\eta+\frac1r-\frac1\eta\Big)=\frac{Q}{\alpha}\, \left(\frac{q-1}{r} \right)+\frac{\gamma}{\alpha}.
\end{align*}
Now $(f)$: since $q\le1$ and $\gamma<\alpha$, $\frac{Q}{\alpha}\, \left(\frac{q-1}{r} \right)+\frac{\gamma}{\alpha} \leq\frac{\gamma}{\alpha}<1$, and $\frac{Q}{\alpha}\, \left(\frac{q-1}{r} \right)+\frac{\gamma}{\alpha}>0$ because $1-q<\gamma r/Q$. The remaining inequalities follow by combining this inequality with items $(b)$, $(d)$, and $(e)$, and using $\beta>0$, $q\leq 1$ and $p^\star>1$. Item $(g)$ follows from $(e)$, $(f)$, and the inequalities $r<s<\eta$ and $q\leq 1<p^\star$.
\end{proof}

\subsection{A weighted interpolation inequality}

The case $r=1$ relies on the following elementary inequality.

\begin{lemma}\label{weighted-L1}
Let $0<\gamma<Q$ and $1-\frac{\gamma}{Q}<m\le1$. There exists $C=C(\mathbb G,\gamma,m)>0$ such that
\begin{equation}\label{weighted-L1-est}
\int_{\mathbb G}|x|_{\mathbb G}^{-\gamma}\,v(x)^m\,dx\le C\,\|v\|_{L^1(\mathbb G)}^{1-\frac{\gamma}{Q}}\,\|v\|_{L^\infty(\mathbb G)}^{m-1+\frac{\gamma}{Q}}
\end{equation}
for every measurable $v\ge0$ with $v\in L^1(\mathbb G)\cap L^\infty(\mathbb G)$.
\end{lemma}
\begin{proof}
We may assume $v\not\equiv0$. Let $R>0$. By Remark~\ref{integ-hom-norm} and homogeneity, $\int_{\{|x|_{\mathbb G}<R\}}|x|_{\mathbb G}^{-\gamma}\,dx=k_1R^{Q-\gamma}$ for some $k_1>0$, so that
$$
\int_{\{|x|_{\mathbb G}<R\}}|x|_{\mathbb G}^{-\gamma}v^m\,dx\le k_1R^{Q-\gamma}\|v\|_{L^\infty(\mathbb G)}^m .
$$
If $m<1$, then $\frac{\gamma}{1-m}>Q$, so that $\chi_{\{|x|_{\mathbb G}\ge R\}}|x|_{\mathbb G}^{-\gamma}\in L^{\frac{1}{1-m}}(\mathbb G)$ with norm $k_2R^{-\gamma+Q(1-m)}$ for some $k_2>0$, again by Remark~\ref{integ-hom-norm} and homogeneity. By H\"older's inequality with exponents $\frac1{1-m}$ and $\frac1m$,
$$
\int_{\{|x|_{\mathbb G}\ge R\}}|x|_{\mathbb G}^{-\gamma}v^m\,dx\le k_2R^{-\gamma+Q(1-m)}\|v\|_{L^1(\mathbb G)}^m ;
$$
this estimate also holds if $m=1$, with $k_2=1$. Choosing $R^Q=\|v\|_{L^1(\mathbb G)}/\|v\|_{L^\infty(\mathbb G)}$, both right-hand sides become a multiple of $$\|v\|_{L^1(\mathbb G)}^{1-\gamma/Q}\|v\|_{L^\infty(\mathbb G)}^{m-1+\gamma/Q},$$ which proves \eqref{weighted-L1-est}.
\end{proof}

\subsection{Proof of Theorem \ref{thm-local-existence}}

\begin{proof}[Proof of Theorem~\ref{thm-local-existence}]
Throughout the proof, $C_0>0$ denotes the constant of Lemma~\ref{Regularizant2} with $p_1=p_2=r>1$, and we set
\begin{equation}\label{choice-of-M}
    M=\max\{1,C_0\}\,\|u_0\|_{L^r(\mathbb G)}.
\end{equation}
In particular, $\|e^{-t(-\mathcal L)^{\frac{\alpha}{2}}}u_0\|_{L^r(\mathbb G)}\le M$ for every $t>0$. 
Recall that whenever Lemmas~\ref{Regularizant2} and~\ref{Regularizant4} are invoked for $1<\alpha<2$, the corresponding Lemmas~\ref{smoooth1} and~\ref{regularizante3}, respectively, are also to be invoked for $\alpha = 2$.
\medskip

\noindent \textbf{(i)} Suppose $r>1$, $\gamma>Q/r$, and \eqref{hyp-infinity} holds. By \eqref{hyp-infinity}, there exist $C_2>0$ and $t_1>0$ with $f(t)\le C_2t^{p^\star}$ for $t\ge t_1$, while $f(t)\le f(t_1)$ for $0\le t\le t_1$. Enlarging $C_2$, we obtain
\begin{equation}\label{bound1-f}
    f(t)\leq g(t):=C_2\bigl(1+t^{p^\star}\bigr),\qquad t\geq 0 .
\end{equation}
Let $\eta$, $\theta_1$, $\theta_2$ and $\beta=\frac{Q}{\alpha}\left(\frac1r-\frac1\eta\right)$ be given by Lemma~\ref{choice-eta1}. For $0<\delta<1$ and $T>0$ (to be chosen later), let $\mathcal K=\mathcal K_T(M+1,\delta)$ be the set defined in \eqref{def-K}, that is,
$$
\mathcal K=
\Big\{
v\ge0 \ \text{measurable}:
\| v(t) \|_{L^r(\mathbb G)}\le M+1,
\quad
t^\beta \|v(t)\|_{L^\eta(\mathbb G)}
\le \delta,
\quad
t\in(0,T)
\Big\}.
$$
We show that, for suitable $\delta$ and $T$, the hypotheses of Lemma~\ref{monotone-scheme} hold with $f$ and $g$ as in \eqref{bound1-f}.

Let $v\in\mathcal K$. By items $(i)$, $(ii)$, and $(v)$ of Lemma \ref{choice-eta1}, we can apply Lemma \ref{Auxprinc1} with $q=r$ and Lemma \ref{Regularizant4} with $p_2=r$ and $p_1=\eta/p^{\star}>1$. Using also Minkowski's integral inequality and Lemma \ref{Regularizant2} with $p_1=p_2=r$, we obtain
\begin{align}\label{contr1}
\begin{aligned}
     & \|\Phi_g(v)(t)\|_{L^r(\mathbb G)} \\
     &\leq \|e^{ -t(-\mathcal L)^{\frac{\alpha}{2}} }\,(u_0)\|_{L^r(\mathbb G)} + C_2 \int_0^t \| e^{-(t-s)(-\mathcal L)^{\frac{\alpha}{2}}} | \cdot |_{\mathbb{G}}^{-\gamma} \|_{L^r(\mathbb{G})} \, ds \\
    &\quad  + \, C_2\int_{0}^{t} \| e^{-(t-s)(-\mathcal L)^{\frac{\alpha}{2}}} \,\big(  | \cdot |_{\mathbb{G}}^{-\gamma} \, v(s)^{p^{\star}}\big) \|_{L^r(\mathbb{G})}\, ds\\
    &\leq C_0\|u_0\|_{L^r(\mathbb G)} + CC_2 \int_0^t  \left[ (t-s)^{-\frac{Q}{\alpha} \left( \frac{1}{\theta_1} - \frac{1}{r} \right)} + (t-s)^{-\frac{Q}{\alpha} \left( \frac{1}{\theta_2} - \frac{1}{r} \right)} \right] \, ds \\
    &\quad  + \, CC_2\int_{0}^{t}  (t-s)^{-\frac{Q}{\alpha}\left(\frac{p^{\star}}{\eta} - \frac{1}{r}\right) - \frac{\gamma}{\alpha}} \|  v(s)^{p^{\star}} \|_{L^{\eta/p^{\star}}(\mathbb{G})}\, ds\\
    & \le C_0\|u_0\|_{L^r(\mathbb G)} + CC_2 \max \{  T^{1-\frac{Q}{\alpha} \left( \frac{1}{\theta_1} - \frac{1}{r} \right)} ,\, T^{1-\frac{Q}{\alpha} \left( \frac{1}{\theta_2} - \frac{1}{r} \right)}
    \} \times \\
&   \quad \int_0^1  \left[ (1-s)^{-\frac{Q}{\alpha} \left( \frac{1}{\theta_1} - \frac{1}{r} \right)} + (1-s)^{-\frac{Q}{\alpha} \left( \frac{1}{\theta_2} - \frac{1}{r} \right)} \right] \, ds \\
    &\quad  + \, CC_2 \left( \sup_{s\in(0,T)}
s^\beta
\|v(s)\|_{L^\eta(\mathbb G)} \right)^{p^{\star}} \int_{0}^{t}  (t-s)^{-\frac{Q}{\alpha}\left(\frac{p^{\star}}{\eta} - \frac{1}{r}\right) - \frac{\gamma}{\alpha}} s^{-\beta p^{\star}}\, ds\\
    &  \leq  C_0\|u_0\|_{L^r(\mathbb G)} + C_3 \max \{  T^{1-\frac{Q}{\alpha} \left( \frac{1}{\theta_1} - \frac{1}{r} \right)} ,\, T^{1-\frac{Q}{\alpha} \left( \frac{1}{\theta_2} - \frac{1}{r} \right)} \}\\
    & \quad  + \, CC_2 \delta^{p^{\star}} t^{ 1 -\frac{Q}{\alpha}\left(\frac{p^{\star}}{\eta} - \frac{1}{r}\right) - \frac{\gamma}{\alpha} -\beta p^{\star} } \int_{0}^{1}  (1-s)^{-\frac{Q}{\alpha}\left(\frac{p^{\star}}{\eta} - \frac{1}{r}\right) - \frac{\gamma}{\alpha}} s^{-\beta p^{\star}}\, ds\\
    &  \leq  C_0\|u_0\|_{L^r(\mathbb G)} + C_3 \max \{  T^{1-\frac{Q}{\alpha} \left( \frac{1}{\theta_1} - \frac{1}{r} \right)} ,\, T^{1-\frac{Q}{\alpha} \left( \frac{1}{\theta_2} - \frac{1}{r} \right)} \}
      + \, C_4 \delta^{p^{\star}},
\end{aligned}
\end{align}
where in the last step we used item $(vii)$ of Lemma~\ref{choice-eta1}, which says that the power of $t$ vanishes. Items $(iv)$, $(vi)$, and $(viii)$ of Lemma \ref{choice-eta1} guarantee the convergence of the integrals above.

Similarly, items $(i)$, $(ii)$, and $(v)$ of Lemma \ref{choice-eta1} allow us to apply Lemma \ref{Auxprinc1} with $q = \eta$ and Lemma \ref{Regularizant4} with $p_2=\eta$ and $p_1=\eta/p^{\star}$. Using also Minkowski's integral inequality and item $(vii)$ of Lemma~\ref{choice-eta1}, we obtain
\begin{align}\label{contr2}
\begin{aligned}
     &t^{\beta}\|\Phi_g(v)(t)\|_{L^\eta(\mathbb G)} \\
    &\leq t^{\beta}\|e^{ -t(-\mathcal L)^{\frac{\alpha}{2}} }\,(u_0)\|_{L^\eta(\mathbb G)} + C_2 t^{\beta}\int_0^t \| e^{-(t-s)(-\mathcal L)^{\frac{\alpha}{2}}} | \cdot |_{\mathbb{G}}^{-\gamma} \|_{L^\eta(\mathbb{G})} \, ds \\
    &\quad  + \, C_2t^{\beta}\int_{0}^{t} \| e^{-(t-s)(-\mathcal L)^{\frac{\alpha}{2}}} \, \big( | \cdot |_{\mathbb{G}}^{-\gamma} \, v(s)^{p^{\star}}\big) \|_{L^\eta(\mathbb{G})}\, ds\\
    &\leq t^{\beta}\|e^{ -t(-\mathcal L)^{\frac{\alpha}{2}} }\,(u_0)\|_{L^\eta(\mathbb G)}
    + CC_2 t^{\beta}\int_0^t  \left[ (t-s)^{-\frac{Q}{\alpha} \left( \frac{1}{\theta_1} - \frac{1}{\eta} \right)} + (t-s)^{-\frac{Q}{\alpha} \left( \frac{1}{\theta_2} - \frac{1}{\eta} \right)} \right] \, ds \\
    &\quad  + \, CC_2t^{\beta}\int_{0}^{t}  (t-s)^{-\frac{Q}{\alpha}\left(\frac{p^{\star}}{\eta} - \frac{1}{\eta}\right) - \frac{\gamma}{\alpha}} \|  v(s)^{p^{\star}} \|_{L^{\eta/p^{\star}}(\mathbb{G})}\, ds\\
    &  \leq  t^{\beta}\|e^{ -t(-\mathcal L)^{\frac{\alpha}{2}} }\,(u_0)\|_{L^\eta(\mathbb G)} + C_5 \max \{  T^{1+\beta-\frac{Q}{\alpha} \left( \frac{1}{\theta_1} - \frac{1}{\eta} \right)} ,\, T^{1+\beta-\frac{Q}{\alpha} \left( \frac{1}{\theta_2} - \frac{1}{\eta} \right)} \}\\
    & \quad  + \, CC_2 \delta^{p^{\star}} t^{ 1 -\frac{Q}{\alpha}\left(\frac{p^{\star}}{\eta} - \frac{1}{\eta}\right) - \frac{\gamma}{\alpha} -\beta p^{\star} +\beta } \int_{0}^{1}  (1-s)^{-\frac{Q}{\alpha}\left(\frac{p^{\star}}{\eta} - \frac{1}{\eta}\right) - \frac{\gamma}{\alpha}} s^{-\beta p^{\star}}\, ds\\
    &  \leq  t^{\beta}\|e^{ -t(-\mathcal L)^{\frac{\alpha}{2}} }\,(u_0)\|_{L^\eta(\mathbb G)} + C_5 \max \{  T^{1+\beta-\frac{Q}{\alpha} \left( \frac{1}{\theta_1} - \frac{1}{\eta} \right)} ,\, T^{1+\beta-\frac{Q}{\alpha} \left( \frac{1}{\theta_2} - \frac{1}{\eta} \right)} \}
      + \, C_6 \delta^{p^{\star}},
\end{aligned}
\end{align}
where items $(iii)$, $(vi)$, and $(ix)$ of Lemma \ref{choice-eta1} guarantee the convergence of the integrals above. The constants $C_3,\dots,C_6$ depend only on $Q,\alpha,\gamma,r,C_2$ and on the exponents of Lemma~\ref{choice-eta1}; in particular, they do not depend on $\delta$, $T$ or $v$.

Fix $0<\delta <1$ such that
\begin{equation}\label{escolhadedelta-1-teo1.1}
    \max\{C_4, C_6\}\, \delta ^{p^{\star}-1}<\dfrac{1}{2}.
\end{equation}
By Lemma \ref{Auxprinc2}, there exists $T_1>0$ such that
$$t^{\beta}\|e^{ -t(-\mathcal L)^{\frac{\alpha}{2}} }\,(u_0)\|_{L^\eta(\mathbb G)} <\frac{\delta}{4} \quad \mbox{ for all } t \in (0,T_1).$$
Since the powers of $T$ in \eqref{contr1} and \eqref{contr2} are positive (items $(iii)$ and $(iv)$ of Lemma \ref{choice-eta1}), we can choose $0<T<T_1$ such that
$$  C_3 \max \{  T^{1-\frac{Q}{\alpha} \left( \frac{1}{\theta_1} - \frac{1}{r} \right)} ,\, T^{1-\frac{Q}{\alpha} \left( \frac{1}{\theta_2} - \frac{1}{r} \right)} \} < \frac{\delta}{2}
\quad\text{and}$$
$$C_5 \max \{  T^{1+\beta-\frac{Q}{\alpha} \left( \frac{1}{\theta_1} - \frac{1}{\eta} \right)} ,\, T^{1+\beta-\frac{Q}{\alpha} \left( \frac{1}{\theta_2} - \frac{1}{\eta} \right)} \}< \frac{\delta}{4}.$$
With these choices, \eqref{contr1}, \eqref{contr2} and \eqref{choice-of-M} give, for every $v\in\mathcal K$ and $t\in(0,T)$,
$$
\|\Phi_g(v)(t)\|_{L^r(\mathbb G)}\le M+\frac\delta2+\frac\delta2\le M+1,
\qquad
t^\beta\|\Phi_g(v)(t)\|_{L^\eta(\mathbb G)}\le\frac\delta4+\frac\delta4+\frac\delta2=\delta,
$$
that is, $\Phi_g(\mathcal K)\subset\mathcal K$. Moreover, $\|e^{-t(-\mathcal L)^{\frac{\alpha}{2}}}u_0\|_{L^r(\mathbb G)}\le M$ and $t^\beta\|e^{-t(-\mathcal L)^{\frac{\alpha}{2}}}u_0\|_{L^\eta(\mathbb G)}<\delta/4$ for $t\in(0,T)$, so $e^{-t(-\mathcal L)^{\frac{\alpha}{2}}}u_0\in\mathcal K$. By Lemma~\ref{monotone-scheme}, problem \eqref{Eqgeral-1} has a nonnegative solution $u\in\mathcal K\subset L^\infty((0,T),L^r(\mathbb G))$. This proves case $(i)$.

\noindent\textbf{(ii)} Suppose $r>1$, $\gamma\leq Q/r$, and both \eqref{hyp-infinity} and \eqref{hyp-zero} hold. If \eqref{hyp-zero} holds for some $q>1$, then it also holds with $q=1$, because $t^{-1}f(t)=t^{q-1}\,t^{-q}f(t)$ and $t^{q-1}\le1$ for $0<t\le1$. Hence we may assume, without loss of generality, that
$$
1-\frac{\gamma r}{Q}<q\le1 .
$$

We first replace $f$ by a simpler majorant. By \eqref{hyp-zero} and \eqref{hyp-infinity} there exist $0<t_0<t_1$ and $K_0>0$ such that $f(t)\le K_0t^q$ for $0\le t\le t_0$ and $f(t)\le K_0t^{p^\star}$ for $t\ge t_1$. For $t_0\le t\le t_1$, since $f$ is non-decreasing, $f(t)\le f(t_1)\le f(t_1)\,t_0^{-q}\,t^{q}$. Consequently, there exists $C_2>0$ such that
\begin{equation}\label{bound2-f}
f(t)\le g(t):=C_2\big(t^q+t^{p^\star}\big),\qquad t\ge0 .
\end{equation}
Note that, unlike \eqref{bound1-f} in case $(i)$, no constant term appears in \eqref{bound2-f}; this is essential, since for $\gamma\le Q/r$ the function $e^{-t(-\mathcal L)^{\frac{\alpha}{2}}}|\cdot|_{\mathbb G}^{-\gamma}$ does not belong to $L^r(\mathbb G)$.

With this majorant at hand, let $\eta$, $s$, $\lambda$ and $\beta$ be given by Lemma~\ref{choice-eta2}. For $0<\delta<1$ and $T>0$ to be chosen later, let $\mathcal K=\mathcal K_T(M+1,\delta)$ be the set defined in \eqref{def-K} with this choice of $\eta$ and $\beta$. For $v\in\mathcal K$ we write
\begin{equation}\label{def-op-caseII}
    \Phi_g(v)(t)=e^{-t(-\mathcal L)^{\frac{\alpha}{2}}}u_0+C_2\,I_{p^\star}(v)(t)+C_2\,I_q(v)(t),
\end{equation}
where, for both $m=q$ and $m=p^\star$,
$$
I_m(v)(t)=\int_0^t e^{-(t-\sigma)(-\mathcal L)^{\frac{\alpha}{2}}}\Big(|\cdot|_{\mathbb G}^{-\gamma}v(\sigma)^m\Big)\,d\sigma .
$$

We estimate $I_{p^\star}$ and $I_{q}$ separately, starting with $I_{p^\star}$. By Lemma~\ref{choice-eta2} $(a),\,(b)$, Lemma~\ref{Regularizant4} applies with $p_2=r$ and $p_1=\eta/p^\star>1$, and also with $p_2=\eta$ and $p_1=\eta/p^\star$. Since $\|v(\sigma)^{p^\star}\|_{L^{\eta/p^\star}(\mathbb G)}=\|v(\sigma)\|^{p^\star}_{L^\eta(\mathbb G)}\le\delta^{p^\star}\sigma^{-\beta p^\star}$, Minkowski's integral inequality, and Lemma~\ref{choice-eta2} $(e),\,(g)$ give
\begin{align}\label{Ip-r}
\|I_{p^\star}(v)(t)\|_{L^r(\mathbb G)}
&\le C\int_0^t(t-\sigma)^{-\frac{Q}{\alpha}\left(\frac{p^{\star}}{\eta} - \frac{1}{r}\right) - \frac{\gamma}{\alpha}}\|v(\sigma)\|^{p^\star}_{L^\eta(\mathbb G)}\,d\sigma\notag\\
&\le C\delta^{p^\star}\int_0^t(t-\sigma)^{ -\frac{Q}{\alpha}\left(\frac{p^{\star}}{\eta} - \frac{1}{r}\right) - \frac{\gamma}{\alpha}}\sigma^{-\beta p^\star}\,d\sigma \notag\\
&= C\,\delta^{p^\star}\,t^{1-\frac{Q}{\alpha}\left(\frac{p^{\star}}{\eta} - \frac{1}{r}\right) - \frac{\gamma}{\alpha}-\beta p^\star} \int_0^1(1-\sigma)^{ -\frac{Q}{\alpha}\left(\frac{p^{\star}}{\eta} - \frac{1}{r}\right) - \frac{\gamma}{\alpha}}\sigma^{-\beta p^\star}\,d\sigma
= C_1\,\delta^{p^\star},
\end{align}
and
\begin{align}\label{Ip-eta}
t^\beta\|I_{p^\star}(v)(t)\|_{L^\eta(\mathbb G)}
&\le Ct^\beta\int_0^t(t-\sigma)^{-\frac{Q}{\alpha}\left(\frac{p^{\star}}{\eta} - \frac{1}{\eta}\right) - \frac{\gamma}{\alpha}}\|v(\sigma)\|^{p^\star}_{L^\eta(\mathbb G)}\,d\sigma\notag\\
&\le C\delta^{p^\star}t^\beta\int_0^t(t-\sigma)^{-\frac{Q}{\alpha}\left(\frac{p^{\star}}{\eta} - \frac{1}{\eta}\right) - \frac{\gamma}{\alpha}}\sigma^{-\beta p^\star}\,d\sigma \notag\\
&= C\,\delta^{p^\star}\,t^{1-\frac{Q}{\alpha}\left(\frac{p^{\star}}{\eta} - \frac{1}{\eta}\right) - \frac{\gamma}{\alpha}-\beta(p^\star-1)} \int_0^1(1-\sigma)^{-\frac{Q}{\alpha}\left(\frac{p^{\star}}{\eta} - \frac{1}{\eta}\right) - \frac{\gamma}{\alpha}}\sigma^{-\beta p^\star}\,d\sigma = C_3\,\delta^{p^\star}.
\end{align}

The term $I_q$ requires an interpolation argument. By H\"older's inequality (interpolation of Lebesgue norms) and the definition of $\lambda$ and $s$ in Lemma~\ref{choice-eta2}, for $v\in\mathcal K$, we have:
$$
\|v(\sigma)\|_{L^s(\mathbb G)}\le\|v(\sigma)\|^{1-\lambda}_{L^r(\mathbb G)}\|v(\sigma)\|^{\lambda}_{L^\eta(\mathbb G)}\le(M+1)^{1-\lambda}\,\delta^\lambda\,\sigma^{-\beta\lambda}.
$$
By Lemma~\ref{choice-eta2} $(d)$, Lemma~\ref{Regularizant4} applies with $p_2=r$ and $p_1=s/q>1$. Hence, since $\|v(\sigma)^q\|_{L^{s/q}(\mathbb G)}=\|v(\sigma)\|^q_{L^s(\mathbb G)}$, using Lemma~\ref{choice-eta2} $(e),\,(g)$, we obtain
\begin{align}\label{Iq-r}
\|I_q(v)(t)\|_{L^r(\mathbb G)}
&\le C\int_0^t(t-\sigma)^{-\frac{Q}{\alpha}\left(\frac{q}{s} - \frac{1}{r}\right) - \frac{\gamma}{\alpha}}\|v(\sigma)\|^q_{L^s(\mathbb G)}\,d\sigma\notag\\
&\le C(M+1)^{q(1-\lambda)}\delta^{q\lambda}\int_0^t(t-\sigma)^{-\frac{Q}{\alpha}\left(\frac{q}{s} - \frac{1}{r}\right) - \frac{\gamma}{\alpha}}\sigma^{-q\beta\lambda}\,d\sigma\notag\\
&= C\,(M+1)^{q(1-\lambda)}\delta^{q\lambda}\,t^{1-\frac{Q}{\alpha}\left(\frac{q}{s} - \frac{1}{r}\right) - \frac{\gamma}{\alpha} - q\beta\lambda} \int_0^1(1-\sigma)^{-\frac{Q}{\alpha}\left(\frac{q}{s} - \frac{1}{r}\right) - \frac{\gamma}{\alpha}}\sigma^{-q\beta\lambda}\,d\sigma\notag\\
&\leq C\, (M+1)^{q(1-\lambda)}\delta^{q\lambda}\,T^{1-\frac{Q}{\alpha}\left(\frac{q}{r} - \frac{1}{r}\right) - \frac{\gamma}{\alpha} }
\end{align}
Next, by Lemma~\ref{choice-eta2} $(b),\,(c)$, we have $\frac1\eta<\frac{\gamma}{Q}+\frac q\eta<\frac{\gamma}{Q}+\frac{p^\star}{\eta}<1$ (since $q\leq 1<p^\star$), so Lemma~\ref{Regularizant4} applies with $p_2=\eta$ and $p_1=\eta/q>1$. Since $\|v(\sigma)^q\|_{L^{\eta/q}(\mathbb G)}=\|v(\sigma)\|^q_{L^\eta(\mathbb G)}\le\delta^q\sigma^{-q\beta}$, we get
\begin{align}\label{Iq-eta}
t^\beta\|I_q(v)(t)\|_{L^\eta(\mathbb G)}
&\le Ct^\beta\int_0^t(t-\sigma)^{-\frac{Q}{\alpha}\left(\frac{q}{\eta} - \frac{1}{\eta}\right) - \frac{\gamma}{\alpha}}\|v(\sigma)\|^q_{L^\eta(\mathbb G)}\,d\sigma\notag\\
&\le C\delta^q\,t^\beta\int_0^t(t-\sigma)^{-\frac{Q}{\alpha}\left(\frac{q}{\eta} - \frac{1}{\eta}\right) - \frac{\gamma}{\alpha}}\sigma^{-q\beta}\,d\sigma\notag\\
&= C\,\delta^{q}\,t^{1 -\frac{Q}{\alpha}\left(\frac{q}{\eta} - \frac{1}{\eta}\right) - \frac{\gamma}{\alpha}+\beta(1-q)} \int_0^1(1-\sigma)^{-\frac{Q}{\alpha}\left(\frac{q}{\eta} - \frac{1}{\eta}\right) - \frac{\gamma}{\alpha}}\sigma^{-q\beta}\,d\sigma\notag\\
&\leq C\,\delta^{q}\,T^{1-\frac{Q}{\alpha}\left(\frac{q}{r} - \frac{1}{r}\right) - \frac{\gamma}{\alpha} }.
\end{align}
Parts $(f)$ and $(g)$ of Lemma~\ref{choice-eta2} guarantee that the last integrals appearing in \eqref{Ip-r}, \eqref{Ip-eta}, \eqref{Iq-r}, and \eqref{Iq-eta} are finite.

Using \eqref{Ip-r}, \eqref{Ip-eta}, \eqref{Iq-r}, and \eqref{Iq-eta} to estimate \eqref{def-op-caseII}, and recalling the choice of $M$ in \eqref{choice-of-M}, we obtain
\begin{align}
\|\Phi_g(v)(t)\|_{L^r(\mathbb G)}&\le M+K_1\delta^{p^\star}+K_2(M+1)^{q(1-\lambda)}\,T^{1-\frac{Q}{\alpha}\left(\frac{q}{r} - \frac{1}{r}\right) - \frac{\gamma}{\alpha} },\label{maps-ii-1}\\
t^\beta\|\Phi_g(v)(t)\|_{L^\eta(\mathbb G)}&\le t^\beta\|e^{-t(-\mathcal L)^{\frac{\alpha}{2}}}u_0\|_{L^\eta(\mathbb G)}+K_3\delta^{p^\star}+K_4\delta^{q}\,T^{1-\frac{Q}{\alpha}\left(\frac{q}{r} - \frac{1}{r}\right) - \frac{\gamma}{\alpha} },\label{maps-ii-2}
\end{align}
for every $v\in\mathcal K$ and $t\in(0,T)$, where  $K_1,\dots,K_4>0$ are constants independent of $\delta$, $T$, $M$ and $v$ (noting that $\delta<1$ was used in \eqref{maps-ii-1}). Fix $0<\delta<1$ such that 
\begin{equation}\label{escolhadedeltacaseiiteo1.1}
    \max\{K_1,K_3\}\,\delta^{p^\star-1}\le\frac14.
\end{equation}
In particular $K_1\delta^{p^\star}\le\frac14$ and $K_3\delta^{p^\star}\le\frac\delta4$. By Lemma~\ref{Auxprinc2}, there exists $T_1>0$ such that $t^\beta\|e^{-t(-\mathcal L)^{\frac{\alpha}{2}}}u_0\|_{L^\eta(\mathbb G)}<\frac\delta4$ for $t\in(0,T_1)$. Since $1-\frac{Q}{\alpha}\left(\frac{q}{r} - \frac{1}{r}\right) - \frac{\gamma}{\alpha}>0$ (Lemma~\ref{choice-eta2} $(f)$), we can choose $0<T<T_1$ such that
$$
K_2(M+1)^{q(1-\lambda)}\,T^{1-\frac{Q}{\alpha}\left(\frac{q}{r} - \frac{1}{r}\right) - \frac{\gamma}{\alpha} }\le\frac14
\qquad\text{and}\qquad
K_4\,\delta^{q}\,T^{1-\frac{Q}{\alpha}\left(\frac{q}{r} - \frac{1}{r}\right) - \frac{\gamma}{\alpha} }\le\frac\delta4 .
$$
Then \eqref{maps-ii-1}--\eqref{maps-ii-2} yield $\|\Phi_g(v)(t)\|_{L^r(\mathbb G)}\le M+\frac12\le M+1$ and $t^\beta\|\Phi_g(v)(t)\|_{L^\eta(\mathbb G)}\le\frac\delta4+\frac\delta4+\frac\delta4<\delta$ for all $t\in(0,T)$, that is, $\Phi_g(\mathcal K)\subset\mathcal K$. As in case $(i)$, $e^{-t(-\mathcal L)^{\frac{\alpha}{2}}}u_0\in\mathcal K$. Since $0\le f\le g$ by \eqref{bound2-f}, Lemma~\ref{monotone-scheme} provides a nonnegative solution $u\in\mathcal K\subset L^\infty((0,T),L^r(\mathbb G))$ of problem \eqref{Eqgeral-1}. This proves case $(ii)$.


\noindent \textbf{(iii)} Finally, assume that $r=1$ and that \eqref{hyp-zero} and \eqref{hyp-integral} hold. Recall that $\gamma<Q$, so that $1-\frac{\gamma}{Q}\in(0,1)$. As in case $(ii)$, we may assume that \eqref{hyp-zero} holds with $1-\frac{\gamma}{Q}<q\le1$. Set
\begin{equation}\label{def-q1andkappa}
    q_1:=1+\frac{\alpha-\gamma}{Q}=p^\star(\alpha,\gamma,1),\qquad \kappa:=\frac{\gamma}{\alpha}+\frac{Q}{\alpha}(q-1)\in(0,1).
\end{equation}
Indeed, $\kappa\le\gamma/\alpha<1$ because $q\le1$, and $\kappa>0$ because $q>1-\gamma/Q$.

As before, we first construct a convenient majorant of $f$. The function $F$ in \eqref{hyp-integral} is continuous and non-decreasing on $[1,\infty)$; we extend it by $F(t)=F(1)=f(1)$ for $0\le t<1$. Then $t\mapsto tF(t)$ is continuous and non-decreasing on $[0,\infty)$, and $f(t)\le tF(t)$ for $t\ge1$. As in case $(ii)$, \eqref{hyp-zero} and the monotonicity of $f$ give $f(t)\le C_2t^q$ for $0\le t\le1$. Hence
\begin{equation}\label{bound3-f}
f(t)\le g(t):=C_2t^q+tF(t),\qquad t\ge0,
\end{equation}
and $g$ is continuous and non-decreasing. We also record two consequences of \eqref{hyp-integral}. First,
\begin{equation}\label{tail-integral}
\varepsilon_1(\tau):=\int_\tau^\infty\sigma^{-q_1}F(\sigma)\,d\sigma\longrightarrow0\qquad\text{as }\tau\to\infty .
\end{equation}
Second, since $F$ is non-decreasing, for $\tau\ge1$,
$$
\varepsilon_1(\tau)\ge\int_\tau^{2\tau}\sigma^{-q_1}F(\sigma)\,d\sigma\ge2^{-q_1}\tau^{1-q_1}F(\tau),
$$
so that
\begin{equation}\label{tail-pointwise}
\tau^{1-q_1}F(\tau)\le2^{q_1}\varepsilon_1(\tau)\longrightarrow0\qquad\text{as }\tau\to\infty .
\end{equation}

Let $u_0\in L^1( \mathbb G)$ and set
$$
A=\|u_0\|_{L^1(\mathbb G)}+1,\qquad B=C_1\|u_0\|_{L^1(\mathbb G)}+1,
$$
where $C_1\ge1$ is a constant such that $\|e^{-t(-\mathcal L)^{\frac{\alpha}{2}}}\phi\|_{L^\infty(\mathbb G)}\le C_1t^{-Q/\alpha}\|\phi\|_{L^1(\mathbb G)}$ and $\|e^{-t(-\mathcal L)^{\frac{\alpha}{2}}}\phi\|_{L^\infty(\mathbb G)}\le C_1\|\phi\|_{L^\infty(\mathbb G)}$ by Lemma~\ref{Regularizant2}, and $\|e^{-t(-\mathcal L)^{\frac{\alpha}{2}}}(|\cdot|_{\mathbb G}^{-\gamma}\phi)\|_{L^\infty(\mathbb G)}\le C_1t^{-\gamma/\alpha}\|\phi\|_{L^\infty(\mathbb G)}$ by Lemma~\ref{Regularizant4} with $p_1=p_2=\infty$ (which is allowed since $0<\gamma/Q<1$), for $\phi\in L^1( \mathbb G)$. 

Let $\mathcal K^1=\mathcal K^1_T(A,B)$ be the set defined in \eqref{def-K1}, with $T\in(0,1]$ to be chosen. By Lemma~\ref{Regularizant2}, $\|e^{-t(-\mathcal L)^{\frac{\alpha}{2}}}u_0\|_{L^1(\mathbb G)}=\|u_0\|_{L^1(\mathbb G)}$, and $t^{Q/\alpha}\|e^{-t(-\mathcal L)^{\frac{\alpha}{2}}}u_0\|_{L^\infty(\mathbb G)}\le C_1\|u_0\|_{L^1(\mathbb G)}$; hence $e^{-t(-\mathcal L)^{\frac{\alpha}{2}}}u_0\in\mathcal K^1$.

Let $v\in\mathcal K^1$ and $s\in(0,T)$. Then $\|v(s)\|_{L^1(\mathbb G)}\le A$ and $\|v(s)\|_{L^\infty(\mathbb G)}\le Bs^{-Q/\alpha}$. Since $F$ is non-decreasing, 
$$v(s)F(v(s))\leq v(s)F\left(\|v(s)\|_{L^\infty(\mathbb G)} \right)\leq  F(Bs^{-Q/\alpha})\,v(s).$$ 
Hence, by Lemma~\ref{weighted-L1} with $m=1$ and with $m=q$,
\begin{align}
\big\||\cdot|_{\mathbb G}^{-\gamma}v(s)F(v(s))\big\|_{L^1(\mathbb G)}&\leq C A^{1-\frac{\gamma}{Q}}B^{\frac{\gamma}{Q}}\,s^{-\frac{\gamma}{\alpha}}F(Bs^{-Q/\alpha}),\label{L1-F}\\
\big\||\cdot|_{\mathbb G}^{-\gamma}v(s)^q\big\|_{L^1(\mathbb G)}&\leq C A^{1-\frac{\gamma}{Q}}B^{q-1+\frac{\gamma}{Q}}\, \left(s^{-{Q}/{\alpha}} \right)^{q-1+\frac{\gamma}{Q}}=  C A^{1-\frac{\gamma}{Q}}B^{q-1+\frac{\gamma}{Q}}\,s^{-\kappa},\label{L1-q}
\end{align}
where $\kappa$ is defined in \eqref{def-q1andkappa}.
 Using the change of variables $\sigma=Bs^{-Q/\alpha}$, for which $s^{-\gamma/\alpha}\,ds=-\frac{\alpha}{Q}B^{\frac{\alpha-\gamma}{Q}}\sigma^{-q_1}\,d\sigma$, we obtain, for $0<t\le T$ (note that $Bt^{-Q/\alpha}\ge1$, since $B\ge1$ and $t\le T\le1$),
\begin{equation}\label{time-integral-F}
\int_0^t s^{-\frac{\gamma}{\alpha}}F(Bs^{-Q/\alpha})\,ds=\frac{\alpha}{Q}B^{\frac{\alpha-\gamma}{Q}}\,\varepsilon_1\big(Bt^{-Q/\alpha}\big).
\end{equation}
Identity \eqref{time-integral-F}, together with \eqref{tail-pointwise}, is where the integral condition \eqref{hyp-integral} enters the proof.

We first estimate $\Phi_g(v)$ in $L^1(\mathbb G)$. By combining  \eqref{bound3-f}, Lemma~\ref{Regularizant2} with $p_1=p_2=1$, \eqref{L1-F}, \eqref{L1-q}, and \eqref{time-integral-F}, we obtain, for $t\in(0,T)$,
\begin{align}
&\|\Phi_g(v)(t)\|_{L^1(\mathbb G)} \notag\\
&\leq \|e^{ -t(-\mathcal L)^{\frac{\alpha}{2}} }\,(u_0)\|_{L^1(\mathbb G)} + C_2 \int_0^t \| e^{-(t-s)(-\mathcal L)^{\frac{\alpha}{2}}} | \cdot |_{\mathbb{G}}^{-\gamma} v(s)^q \|_{L^1(\mathbb{G})} \, ds \notag\\
    &\quad  + \,\int_{0}^{t} \| e^{-(t-s)(-\mathcal L)^{\frac{\alpha}{2}}} \,\big(  | \cdot |_{\mathbb{G}}^{-\gamma} \, v(s)F(v(s))\big) \|_{L^1(\mathbb{G})}\, ds \notag\\
&\le\|u_0\|_{L^1(\mathbb G)}+C_2\int_0^t\big\||\cdot|_{\mathbb G}^{-\gamma}v(s)^q\big\|_{L^1(\mathbb G)}\,ds+\int_0^t\big\||\cdot|_{\mathbb G}^{-\gamma}v(s)F(v(s))\big\|_{L^1(\mathbb G)}\,ds\notag\\
& \leq \|u_0\|_{L^1(\mathbb G)}+ C_2C A^{1-\frac{\gamma}{Q}}B^{q-1+\frac{\gamma}{Q}}\,\int_0^t s^{-\kappa}ds + C A^{1-\frac{\gamma}{Q}}B^{\frac{\gamma}{Q}}\,\int_0^t s^{-\frac{\gamma}{\alpha}}F(Bs^{-Q/\alpha}) ds\notag\\
&\le\|u_0\|_{L^1(\mathbb G)}+K_1\Big(T^{1-\kappa}+\varepsilon_1\big(BT^{-Q/\alpha}\big)\Big),\label{L1-final}
\end{align}
where $K_1$ depends on $A$, $B$, but not on $T$ or $v$. Here we used that $\varepsilon_1$ is non-increasing.

On the other hand,
\begin{align}\label{linftybound111}
&t^{Q/\alpha}\|\Phi_g(v)(t)\|_{L^\infty(\mathbb G)} \notag \\
&\leq t^{Q/\alpha}\|e^{ -t(-\mathcal L)^{\frac{\alpha}{2}} }\,(u_0)\|_{L^{\infty}(\mathbb G)} + \,t^{Q/\alpha}\int_{0}^{t} \| e^{-(t-s)(-\mathcal L)^{\frac{\alpha}{2}}} \,\big(  | \cdot |_{\mathbb{G}}^{-\gamma} \, g(v(s))\big) \|_{L^{\infty}(\mathbb{G})}\, ds.
\end{align}
The $L^\infty$ estimate for the last integral is more delicate, because a direct application of the smoothing effect (Lemma~\ref{Regularizant2} with $p_1=1$ and $p_2=\infty$) yields the non-integrable factor $(t-s)^{-Q/\alpha}$ near $s=t$.
To overcome this, we fix $t\in(0,T)$ and split $\int_0^t=\int_0^{t/2}+\int_{t/2}^t$. Then, for $s\in(0,t/2)$, we apply Lemma~\ref{Regularizant2} with $p_1=1$ and $p_2=\infty$, use the estimate $(t-s)^{-Q/\alpha}\le2^{Q/\alpha}t^{-Q/\alpha}$, and repeat the calculation leading to \eqref{L1-final}, obtaining:
\begin{align}\label{linftybound112}
t^{\frac Q\alpha}\int_0^{t/2} \Big\|e^{-(t-s)(-\mathcal L)^{\frac{\alpha}{2}}}\big(|\cdot|_{\mathbb G}^{-\gamma}g(v(s))\big)\,\Big\|_{L^\infty(\mathbb G)}ds
\le2^{\frac Q\alpha}C_3\Big(T^{1-\kappa}+\varepsilon_1\big(BT^{-Q/\alpha}\big)\Big),
\end{align}
where $C_3>0$ is a constant independent of $T$ and $v$.

Since $\tau\mapsto\tau^q$ and $\tau\mapsto\tau F(\tau)$ are non-decreasing and $\|v(s)\|_{L^\infty(\mathbb G)}\leq Bs^{-Q/\alpha}\leq  B(t/2)^{-Q/\alpha}$ for $s\ge t/2$, using \eqref{bound3-f}, we obtain
\begin{equation}\label{gbound-l1-222}
    \|g(v(s))\|_{L^\infty(\mathbb G)}\le C_2B^q\Big(\frac t2\Big)^{-\frac{qQ}{\alpha}}+B\Big(\frac t2\Big)^{-\frac Q\alpha}F\Big(B\Big(\frac t2\Big)^{-\frac Q\alpha}\Big),\qquad s\in(t/2,t).
\end{equation}
For $s\in(t/2,t)$, we apply Lemma~\ref{Regularizant4} with $p_1=p_2=\infty$, together with \eqref{gbound-l1-222} and the estimate
$\int_{t/2}^t(t-s)^{-\gamma/\alpha}\,ds=\frac{\alpha}{\alpha-\gamma}(t/2)^{1-\gamma/\alpha}$, to obtain:
\begin{align}\label{linftybound113}
    &t^{\frac Q\alpha}\int_{t/2}^t \Big\|e^{-(t-s)(-\mathcal L)^{\frac{\alpha}{2}}}\big(|\cdot|_{\mathbb G}^{-\gamma}g(v(s))\big)\Big\|_{L^\infty(\mathbb G)}\,ds\notag\\
    & \leq C_1t^{\frac Q\alpha}\int_{t/2}^t   (t-s)^{-\frac{\gamma}{\alpha}} \|g(v(s))\|_{L^\infty(\mathbb G)} \,ds\notag\\
    & \leq \frac{2^{-1+\frac{\gamma}{\alpha}}C_1\alpha}{\alpha-\gamma} t^{1-\frac{\gamma}{\alpha}+\frac Q\alpha} \Big[ C_2B^q\Big(\frac t2\Big)^{-\frac{qQ}{\alpha}}+B\Big(\frac t2\Big)^{-\frac Q\alpha}F\Big(B\Big(\frac t2\Big)^{-\frac Q\alpha}\Big) \Big] \notag\\
&\le C\Big(B^q\,t^{1-\kappa}+B\,t^{1-\frac{\gamma}{\alpha}}F\big(2^{\frac Q\alpha}Bt^{-\frac Q\alpha}\big)\Big),
\end{align}
where we used $\frac{Q}{\alpha}(1-q)+1-\frac{\gamma}{\alpha}=1-\kappa$. Writing $\tau=2^{Q/\alpha}Bt^{-Q/\alpha}$ and noting that $1-\frac{\gamma}{\alpha}=\frac Q\alpha(q_1-1)$, where $q_1$ is defined in \eqref{def-q1andkappa}, we have $t^{1-\gamma/\alpha}=(2^{Q/\alpha}B)^{q_1-1}\tau^{1-q_1}$, and therefore, by \eqref{tail-pointwise},
\begin{equation}\label{linftybound114}
    B\,t^{1-\frac{\gamma}{\alpha}}F\big(2^{\frac Q\alpha}Bt^{-\frac Q\alpha}\big)\le C B^{q_1}\,\varepsilon_1\big(2^{\frac Q\alpha}Bt^{-\frac Q\alpha}\big)\le CB^{q_1}\,\varepsilon_1\big(BT^{-\frac Q\alpha}\big).
\end{equation}
Once again, we use the fact that $\varepsilon_1$ is non-increasing.

Combining estimates \eqref{linftybound111}, \eqref{linftybound112}, \eqref{linftybound113}, and \eqref{linftybound114},
and using $t^{Q/\alpha}\|e^{-t(-\mathcal L)^{\frac{\alpha}{2}}}u_0\|_{L^\infty(\mathbb G)}\le C_1\|u_0\|_{L^1(\mathbb G)}$, we find $K_2>0$, independent of $T$ and $v$, such that
\begin{equation}\label{Linf-final}
t^{\frac Q\alpha}\|\Phi_g(v)(t)\|_{L^\infty(\mathbb G)}\le C_1\|u_0\|_{L^1(\mathbb G)}+K_2\Big(T^{1-\kappa}+\varepsilon_1\big(BT^{-Q/\alpha}\big)\Big),\qquad t\in(0,T).
\end{equation}

Finally, by \eqref{tail-integral} and since $\kappa<1$ (by \eqref{def-q1andkappa}), we can choose $T\in(0,1]$ such that
$$
\max\{K_1,K_2\}\big(T^{1-\kappa}+\varepsilon_1(BT^{-Q/\alpha})\big)\le1 .
$$ Then \eqref{L1-final} and \eqref{Linf-final} give $\|\Phi_g(v)(t)\|_{L^1(\mathbb G)}\le A$ and $t^{Q/\alpha}\|\Phi_g(v)(t)\|_{L^\infty(\mathbb G)}\le B$ for all $t\in(0,T)$ and $v\in\mathcal K^1$, that is, $\Phi_g(\mathcal K^1)\subset\mathcal K^1$. Since $0\le f\le g$ by \eqref{bound3-f}, Lemma~\ref{monotone-scheme} provides a nonnegative solution $u\in\mathcal K^1\subset L^\infty((0,T),L^1(\mathbb G))$ of problem \eqref{Eqgeral-1}. 

We now prove the last assertion of Theorem~\ref{thm-local-existence}, namely that $u(t)\to u_0$ in $L^r(\mathbb G)$ as $t\to0^+$. We first note that $e^{-t(-\mathcal L)^{\frac\alpha2}}u_0\to u_0$ in $L^r(\mathbb G)$ for $1\le r<\infty$. For $\alpha=2$ this is the strong continuity of the heat semigroup \cite[Theorem 3.1]{FOLLAND1}. For $0<\alpha<2$ it follows from \eqref{subordination-formula-1} and property $(ii)$ of $\eta_t^{\alpha/2}$, which give
$$
\big\|e^{-t(-\mathcal L)^{\frac\alpha2}}u_0-u_0\big\|_{L^r(\mathbb G)}\le\int_0^\infty\eta_1^{\alpha/2}(\sigma)\,\big\|e^{t^{2/\alpha}\sigma\mathcal L}u_0-u_0\big\|_{L^r(\mathbb G)}\,d\sigma ,
$$
and the right-hand side tends to zero by dominated convergence, since the integrand is bounded by $2\|u_0\|_{L^r(\mathbb G)}\eta_1^{\alpha/2}(\sigma)$. It therefore suffices to show that the Duhamel term $$D(t):=u(t)-e^{-t(-\mathcal L)^{\frac\alpha2}}u_0= \int_{0}^{t} e^{-(t-s)(-\mathcal L)^{\frac{\alpha}{2}}} \Big(  | \cdot |_{\mathbb{G}}^{- \gamma} \, f(u(s))\Big) ds\ge0$$ tends to zero as $t\to0^+$ in $L^r(\mathbb G)$.

All the estimates in the proof of Theorem~\ref{thm-local-existence} involve only the values of $v$ on $(0,t)$, so they remain valid with $T$ replaced by any $t\in(0,T)$. Since $u=\Phi_f(u)\le\Phi_g(u)$, they apply to $u$ itself.

In case $(iii)$, \eqref{L1-final} with $T$ replaced by $t$ gives $\|D(t)\|_{L^1(\mathbb G)}\le K_1\big(t^{1-\kappa}+\varepsilon_1(Bt^{-Q/\alpha})\big)$, which tends to zero as $t\to0^+$ by \eqref{tail-integral}.

In cases $(i)$ and $(ii)$, let $$m(t)=\sup_{0<s<t}s^\beta\|u(s)\|_{L^\eta(\mathbb G)}\le\delta$$ and $$\varepsilon(t)=\sup_{0<s<t}s^\beta\|e^{-s(-\mathcal L)^{\frac\alpha2}}u_0\|_{L^\eta(\mathbb G)},$$ which tends to zero as $t\to0^+$ by Lemma~\ref{Auxprinc2}. In case $(i)$, arguing as in \eqref{contr2}, we obtain
\begin{align*}
     s^{\beta}\|u(s)\|_{L^\eta(\mathbb G)}
     &\leq  s^{\beta}\|e^{ -s(-\mathcal L)^{\frac{\alpha}{2}} }\,u_0\|_{L^\eta(\mathbb G)}\\
     &+ C_5 \max \{  t^{1+\beta-\frac{Q}{\alpha} \left( \frac{1}{\theta_1} - \frac{1}{\eta} \right)} ,\, t^{1+\beta-\frac{Q}{\alpha} \left( \frac{1}{\theta_2} - \frac{1}{\eta} \right)} \}
      + \, C_6 \delta^{p^{\star}-1}  \sup_{0<s<t}s^{\beta}\|u(s)\|_{L^\eta(\mathbb G)}.
\end{align*}
It follows from this, Lemma \ref{choice-eta1} $(iii)$, and the choice of $\delta$ in \eqref{escolhadedelta-1-teo1.1} that
$$m(t)\le\varepsilon(t)+ C_5 \max \{  t^{1+\beta-\frac{Q}{\alpha} \left( \frac{1}{\theta_1} - \frac{1}{\eta} \right)} ,\, t^{1+\beta-\frac{Q}{\alpha} \left( \frac{1}{\theta_2} - \frac{1}{\eta} \right)} \}+\frac12m(t),$$
so that $m(t)\to0$ as $t\to0^+$. As a consequence of this, and using Lemma~\ref{choice-eta1} $(iv)$ and a calculation similar to that in \eqref{contr1}, we conclude that 
$$\|D(t)\|_{L^r(\mathbb G)}\le C_3 \max \{  t^{1-\frac{Q}{\alpha} \left( \frac{1}{\theta_1} - \frac{1}{r} \right)} ,\, t^{1-\frac{Q}{\alpha} \left( \frac{1}{\theta_2} - \frac{1}{r} \right)} \}+C_4m(t)^{p^\star}\to0, \quad \mbox{as }t\to0^+ .$$

Case $(ii)$ is treated similarly. The choice of $\delta$ in \eqref{escolhadedeltacaseiiteo1.1},  \eqref{Ip-eta}, and \eqref{Iq-eta}  give $m(t)\le\varepsilon(t)+\frac14m(t)+K_4\delta^q t^{1-\frac{Q}{\alpha}\left(\frac{q}{r} - \frac{1}{r}\right) - \frac{\gamma}{\alpha} }$, so that $m(t)\to0$ as $t\to0^+$, and then \eqref{Ip-r} and \eqref{Iq-r} give $\|D(t)\|_{L^r(\mathbb G)}\le K_1m(t)^{p^\star}+K_2(M+1)^{q(1-\lambda)}t^{1-\frac{Q}{\alpha}\left(\frac{q}{r} - \frac{1}{r}\right) - \frac{\gamma}{\alpha} }\to0$. This completes the proof of Theorem~\ref{thm-local-existence}.

\end{proof}


\subsection{Uniqueness: proof of Theorem \ref{thm-uniqueness}}

\begin{proof}[Proof of Theorem~\ref{thm-uniqueness}]
Let $\eta$, $\beta$ and $L$ be as in the statement.
By Lemma~\ref{choice-eta1} $(v)$, $(vi)$, $(vii)$, and $(ix)$ if $\gamma>Q/r$, and by Lemma~\ref{choice-eta2} $(b)$, $(e)$, $(f)$ and $(g)$ if $\gamma\le Q/r$, we have
\begin{equation}\label{uniq-exponents}
\frac\gamma Q+\frac{p^\star}\eta<1,\quad \frac Q\alpha\, \left( \frac{p^\star}{\eta} - \frac{1}{\eta} \right)+\frac\gamma\alpha<1,\quad\beta p^\star<1,\quad \frac Q\alpha\, \left( \frac{p^\star}{\eta} - \frac{1}{\eta} \right)+\frac\gamma\alpha+\beta(p^\star-1)=1 .
\end{equation}
Hence Lemma~\ref{Regularizant4} (Lemma~\ref{regularizante3} if $\alpha=2$) applies with $p_1=p_2=\eta$ and with $p_1=\eta/p^\star$, $p_2=\eta$, and gives
\begin{equation}\label{uniq-smoothing}
\begin{aligned}
\big\|e^{-\tau(-\mathcal L)^{\frac\alpha2}}\big(|\cdot|_{\mathbb G}^{-\gamma}\phi\big)\big\|_{L^\eta(\mathbb G)}&\le C\tau^{-\frac\gamma\alpha}\|\phi\|_{L^\eta(\mathbb G)},\\
\big\|e^{-\tau(-\mathcal L)^{\frac\alpha2}}\big(|\cdot|_{\mathbb G}^{-\gamma}\psi\big)\big\|_{L^\eta(\mathbb G)}&\le C\tau^{-  \frac Q\alpha\, \left( \frac{p^\star}{\eta} - \frac{1}{\eta} \right)-\frac\gamma\alpha}\|\psi\|_{L^{\eta/p^\star}(\mathbb G)}
\end{aligned}
\end{equation}
for $\tau>0$, $ \phi \in L^\eta(\mathbb G)$ and $\psi \in L^{\eta/p^\star}(\mathbb G)$. Let 
$$C_\ast=LC\max \left\{ \int_0^1 (1-\sigma)^{-\frac\gamma\alpha}\sigma^{-\beta}\, d\sigma,\, \int_0^1 (1-\sigma)^{-  \frac Q\alpha\, \left( \frac{p^\star}{\eta} - \frac{1}{\eta} \right)-\frac\gamma\alpha}\sigma^{-\beta p^{\star}}\, d\sigma  \right\}\,\,\left( <\infty \mbox{ by } \eqref{uniq-exponents}\right)$$
and choose $\delta>0$ such that $2C_\ast\delta^{p^\star-1}\le\frac14$.

Let $u,v$ be two solutions on $(0,T)$ with the same initial datum $0\le u_0\in L^r(\mathbb G)$, satisfying \eqref{uniqueness-class}, and let $w=|u-v|$. By \eqref{mild-sol}, \eqref{hyp-lip} and the positivity of the kernel,
\begin{equation}\label{uniq-ineq}
w(s)\le L\int_0^se^{-(s-\sigma)(-\mathcal L)^{\frac\alpha2}}\Big(|\cdot|_{\mathbb G}^{-\gamma}\big(1+u(\sigma)^{p^\star-1}+v(\sigma)^{p^\star-1}\big)w(\sigma)\Big)\,d\sigma,\qquad s\in(0,T).
\end{equation}
By H\"older's inequality, $$\|u(\sigma)^{p^\star-1}w(\sigma)\|_{L^{\eta/p^\star}(\mathbb G)}\le\|u(\sigma)\|_{L^\eta(\mathbb G)}^{p^\star-1}\|w(\sigma)\|_{L^\eta(\mathbb G)},$$ 
and
$$
\|v(\sigma)^{p^\star-1}w(\sigma)\|_{L^{\eta/p^\star}(\mathbb G)}\le\|v(\sigma)\|_{L^\eta(\mathbb G)}^{p^\star-1}\|w(\sigma)\|_{L^\eta(\mathbb G)}.$$

We first show that $w$ vanishes near $t=0$. Choose $t_1\in(0,T)$ such that $C_\ast s^{1-\gamma/\alpha}\le\frac14$ for all $s\in (0,t_1]$, and let $0<s<t\leq t_1$.
By \eqref{uniq-ineq}, Minkowski's inequality, \eqref{uniq-exponents}, \eqref{uniq-smoothing}, \eqref{uniqueness-class}, and the choice of $\delta$,
\begin{align*}
&s^\beta\|w(s)\|_{L^\eta(\mathbb G)} \leq Ls^\beta\int_0^s \left\|e^{-(s-\sigma)(-\mathcal L)^{\frac\alpha2}}\Big(|\cdot|_{\mathbb G}^{-\gamma}\big(1+u(\sigma)^{p^\star-1}+v(\sigma)^{p^\star-1}\big)w(\sigma)\Big) \right\|_{L^\eta(\mathbb G)}\,d\sigma\\
& \leq Ls^\beta\int_0^s  \left( \left\|e^{-(s-\sigma)(-\mathcal L)^{\frac\alpha2}} |\cdot|_{\mathbb G}^{-\gamma}w(\sigma) \right\|_{L^\eta(\mathbb G)} + \left\|e^{-(s-\sigma)(-\mathcal L)^{\frac\alpha2}} |\cdot|_{\mathbb G}^{-\gamma} u(\sigma)^{p^\star-1}w(\sigma) \right\|_{L^\eta(\mathbb G)} \right. \\
& \qquad \left. +   \left\|e^{-(s-\sigma)(-\mathcal L)^{\frac\alpha2}} |\cdot|_{\mathbb G}^{-\gamma} v(\sigma)^{p^\star-1}w(\sigma) \right\|_{L^\eta(\mathbb G)} \right)\,d\sigma\\
& \leq LCs^\beta\int_0^s  \left( (s-\sigma)^{-\frac\gamma\alpha} \left\|w(\sigma) \right\|_{L^\eta(\mathbb G)} + (s-\sigma)^{-  \frac Q\alpha\, \left( \frac{p^\star}{\eta} - \frac{1}{\eta} \right)-\frac\gamma\alpha}\| u(\sigma)^{p^\star-1}w(\sigma) \|_{L^{\eta/p^\star}(\mathbb G)}\right. \\
& \qquad \left. + (s-\sigma)^{-  \frac Q\alpha\, \left( \frac{p^\star}{\eta} - \frac{1}{\eta} \right)-\frac\gamma\alpha}\| v(\sigma)^{p^\star-1}w(\sigma) \|_{L^{\eta/p^\star}(\mathbb G)} \right)\,d\sigma\\
&\le LC\,s^\beta\int_0^s\Big((s-\sigma)^{-\frac\gamma\alpha}\sigma^{-\beta}+2\delta^{p^\star-1}(s-\sigma)^{-  \frac Q\alpha\, \left( \frac{p^\star}{\eta} - \frac{1}{\eta} \right)-\frac\gamma\alpha}\sigma^{-\beta p^\star}\Big)\,d\sigma\; \left( \sup_{0<\sigma<t}\sigma^\beta\|w(\sigma)\|_{L^\eta(\mathbb G)}\right)\\
&\le C_\ast\Big(s^{1-\frac\gamma\alpha}+2\delta^{p^\star-1}\Big)\left( \sup_{0<\sigma<t}\sigma^\beta\|w(\sigma)\|_{L^\eta(\mathbb G)}\right) \leq \frac{1}{2} \left( \sup_{0<\sigma<t}\sigma^\beta\|w(\sigma)\|_{L^\eta(\mathbb G)}\right).
\end{align*}
It follows that  $\sup_{0<s<t}s^\beta\|w(s)\|_{L^\eta(\mathbb G)}=0$, and hence, $w(t)=0$ for almost every $t\in (0,t_1)$.

Away from $t=0$ the weight $t^\beta$ is no longer needed, and we can propagate the identity $u=v$ in small time steps. By \eqref{uniqueness-class},
$$ \|u(\sigma)\|_{L^\eta(\mathbb G)} \leq \delta t_1^{-\beta} , \mbox{ and } \quad \|v(\sigma)\|_{L^\eta(\mathbb G)} \leq \delta t_1^{-\beta} , \quad \mbox{ for almost every } \sigma\in (t_1,T). $$
Choose $h>0$ such that
$$
LC\left(\frac{\alpha}{\alpha-\gamma}h^{1-\frac\gamma\alpha}+\frac{2(\delta t_1^{-\beta})^{p^\star-1}}{1-  \frac Q\alpha\, \left( \frac{p^\star}{\eta} - \frac{1}{\eta} \right)-\frac\gamma\alpha}h^{1-  \frac Q\alpha\, \left( \frac{p^\star}{\eta} - \frac{1}{\eta} \right)-\frac\gamma\alpha}\right)\le\frac12 .
$$
Assume that $w=0$ on $(0,t_\ast)$ for some $t_\ast\in[t_1,T)$. We estimate 
$
\sup_{t_\ast<s<t}\|w(s)\|_{L^\eta(\mathbb G)}$ for  $t\in(t_\ast,\min\{t_\ast+h,T\}]$. Let $t_\ast<s<t\leq \min\{t_\ast+h,T\}$. Since the integrand in \eqref{uniq-ineq} vanishes for $\sigma<t_\ast$, the same estimates as above yield:
\begin{align*}
\|w(s)\|_{L^\eta(\mathbb G)} &\le   LC\,\int_{t_\ast}^s\Big((s-\sigma)^{-\frac\gamma\alpha}+2(\delta t_1^{-\beta})^{p^\star-1}(s-\sigma)^{-  \frac Q\alpha\, \left( \frac{p^\star}{\eta} - \frac{1}{\eta} \right)-\frac\gamma\alpha}\Big)\,d\sigma\; \left( \sup_{t_\ast<\sigma<t}\|w(\sigma)\|_{L^\eta(\mathbb G)}\right)\\
&\leq \frac{1}{2} \left( \sup_{t_\ast<\sigma<t}\|w(\sigma)\|_{L^\eta(\mathbb G)}\right).
\end{align*}
Therefore $
\sup_{t_\ast<s<t}\|w(s)\|_{L^\eta(\mathbb G)}=0$, and hence $w(t)=0$ for almost every $t\in (0,\min\{t_\ast+h,T\})$. Since $h$ does not depend on $t_\ast$, finitely many steps give $w=0$ on $(0,T)$, that is, $u=v$.


It remains to check that the solutions given by Theorem~\ref{thm-local-existence} belong to the uniqueness class. Assume the hypotheses of Theorem~\ref{thm-local-existence} $(i)$ or $(ii)$. In case $(ii)$, \eqref{hyp-zero} implies $f(0)=0$, and then \eqref{hyp-lip} gives $f(t)\le2Lt$ for $0\le t\le1$, so that \eqref{hyp-zero} holds with $q=1$.
We may therefore repeat the argument in case $(ii)$ with $q=1$, and hence with the exponents $\eta$ and $\beta$ specified in the statement. In the proofs of cases $(i)$ and $(ii)$, the parameter $\delta\in(0,1)$ is only required to be sufficiently small, so we may choose it smaller than the value used in the present proof. The solution obtained then belongs to $\mathcal K_T(M+1,\delta)$ and therefore satisfies \eqref{uniqueness-class}.
\end{proof}

\section{Nonexistence: proof of Theorem~\ref{thm-nonexistence}}\label{sec-nonexistence}

Throughout this section, $d$ denotes the Carnot--Carath\'eodory distance introduced in Section~\ref{section2}, and for $\rho>0$ we set
$$
B_\rho=\{x\in\mathbb G:\ d(0,x)<\rho\},\qquad \chi_\rho=\chi_{B_\rho},\qquad B(z,\rho)=\{x\in\mathbb G:\ d(z,x)<\rho\}.
$$
By left invariance and homogeneity, $|B(z,\rho)|=|B_1|\rho^Q$ for every $z\in\mathbb G$ and $\rho>0$, so that $\|\chi_\rho\|_{L^r(\mathbb G)}=|B_1|^{1/r}\rho^{Q/r}$. Since $x\mapsto d(0,x)$ is a homogeneous norm, there exists $c_0\ge1$ such that
\begin{equation}\label{norm-equivalence}
c_0^{-1}d(0,x)\le|x|_{\mathbb G}\le c_0\,d(0,x),\qquad x\in\mathbb G .
\end{equation}
In particular, $|y^{-1}\circ x|_{\mathbb G}\le c_0\,d(0,y^{-1}\circ x)=c_0\,d(y,x)$, and
\begin{equation}\label{weight-lower}
|x|_{\mathbb G}^{-\gamma}\,\chi_\rho(x)\ge c_0^{-\gamma}\rho^{-\gamma}\chi_\rho(x),\qquad x\in\mathbb G,\ \rho>0 .
\end{equation}

\begin{lemma}\label{Lem1-1}
Let $0<\alpha\le2$. There exists a constant $c_\ast=c_\ast(\mathbb G,\alpha)\in(0,1]$ such that, for all $\rho,t>0$,
$$
e^{-t(-\mathcal L)^{\frac{\alpha}{2}}}\chi_{\rho}
\geq
c_\ast\left(\frac{\rho}{\rho+t^{1/\alpha}}\right)^Q
\chi_{\rho+t^{1/\alpha}} .
$$
\end{lemma}
\begin{proof}
Let $s=t^{1/\alpha}$, $m=\min\{\rho,s\}$, and fix $x\in B_{\rho+s}$, so that $r_0:=d(0,x)<\rho+s$. We claim that there exists $z\in\mathbb G$ such that
\begin{equation}\label{ball-claim}
B(z,m/2)\subset B_\rho\qquad\text{and}\qquad d(y,x)<2s\ \text{ for all } y\in B(z,m/2).
\end{equation}
If $r_0\le s+m/2$, we take $z=0$. Then $B(0,m/2)\subset B_\rho$ because $m/2<\rho$, and $d(y,x)<m/2+r_0\le s+m\le2s$ for $y\in B(0,m/2)$. If $r_0>s+m/2$, let $\varsigma$ be a length-minimizing curve from $0$ to $x$ and let $z$ be the point of $\varsigma$ with $d(0,z)=r_0-s-m/2$. Then $d(z,x)=s+m/2$. For $y\in B(z,m/2)$ we have $d(0,y)<r_0-s<\rho$ and $d(y,x)<s+m\le2s$, which proves \eqref{ball-claim}.

By \eqref{ball-claim}, $|y^{-1}\circ x|_{\mathbb G}\le c_0d(y,x)\le 2c_0t^{1/\alpha}$ for $y\in B(z,m/2)$. Hence, by \eqref{kernel-lower-local} with $\kappa=2c_0$,
\begin{align*}
\big[e^{-t(-\mathcal L)^{\frac{\alpha}{2}}}\chi_{\rho}\big](x)&\ge\int_{B(z,m/2)}h^\alpha_t(y^{-1}\circ x)\,dy\ge c(2c_0)\,t^{-Q/\alpha}\,|B_1|\Big(\frac m2\Big)^Q\\
&=2^{-Q}c(2c_0)|B_1|\Big(\frac ms\Big)^Q .
\end{align*}
Finally, $m/s\ge\rho/(\rho+s)$. This is clear if $m=s$, and if $m=\rho$ it follows from $\rho/s\ge\rho/(\rho+s)$. The lemma follows with $c_\ast=\min\{1,2^{-Q}c(2c_0)|B_1|\}$.
\end{proof}

The following lemma was established in \cite[Lemma 4.2]{Laister1}.

\begin{lemma}\label{lem9}
Let $f:[0,\infty )\rightarrow [0,\infty )$ be non-decreasing and $q>1$. The following conditions are equivalent:
\begin{enumerate}[label=(\roman*)]
\item There exist $\theta>1$ and a sequence $\{s_k\}_{k\ge1}\subset(0,\infty)$ such that $s_{k+1}\geq\theta s_k$ for all $k$ and $\sum_{k=1}^{\infty }s_{k}^{-q}f(s_k)=\infty$;
\item $\int_{1}^{\infty }\sigma ^{-q}F(\sigma )\,d\sigma =\infty$, where $F(\sigma)=\sup _{1\leq t\leq \sigma}f(t)/t$.
\end{enumerate}
\end{lemma}

For the limiting case $\gamma=Q/r$ we need two further facts. First,
\begin{equation}\label{polar}
\int_{\mathbb G}\varphi(d(0,x))\,dx=Q|B_1|\int_0^\infty\varphi(s)\,s^{Q-1}\,ds
\end{equation}
for every measurable $\varphi:(0,\infty)\to[0,\infty)$, 
where the integrals are understood in the extended sense, see \cite[Proposition 5.4.4]{BONFIGLIOLI}. Second, we have the following lower bound.

\begin{lemma}\label{lem-annulus}
Let $0<\alpha\le2$ and $0<\gamma<Q$. There exists $c_1=c_1(\mathbb G,\alpha,\gamma)>0$ such that, for all $\tau,\rho>0$,
$$
\big[e^{-\tau(-\mathcal L)^{\frac{\alpha}{2}}}\big(|\cdot|_{\mathbb G}^{-\gamma}\chi_\rho\big)\big](x)\ge c_1\,d(0,x)^{-\gamma}\qquad\text{whenever }\tau^{1/\alpha}\le d(0,x)\le\rho/2 .
$$
\end{lemma}
\begin{proof}
Let $x$ be such that $\tau^{1/\alpha}\le d(0,x)\le\rho/2$, and let $y\in B(x,\tau^{1/\alpha}/2)$. Then $d(0,y)<d(0,x)+\tau^{1/\alpha}/2\le\frac34\rho$, so $y\in B_\rho$, and, by \eqref{norm-equivalence}, $|y|_{\mathbb G}\le c_0d(0,y)\le\frac32c_0\,d(0,x)$. Moreover, $|y^{-1}\circ x|_{\mathbb G}\le c_0d(y,x)\le c_0\tau^{1/\alpha}$. By \eqref{kernel-lower-local} with $\kappa=c_0$,
\begin{align*}
\big[e^{-\tau(-\mathcal L)^{\frac{\alpha}{2}}}\big(|\cdot|_{\mathbb G}^{-\gamma}\chi_\rho\big)\big](x)&\ge\int_{B(x,\tau^{1/\alpha}/2)}h^\alpha_\tau(y^{-1}\circ x)\,|y|_{\mathbb G}^{-\gamma}\,dy\\
&\ge c(c_0)\,\tau^{-\frac Q\alpha}\Big(\frac32c_0\,d(0,x)\Big)^{-\gamma}|B_1|\,2^{-Q}\tau^{\frac Q\alpha},
\end{align*}
which is the claim.
\end{proof}

Part $(e)$ of Theorem~\ref{thm-nonexistence} relies on initial data which are not concentrated, but decay slowly at infinity. We need the following simple lower bound.

\begin{lemma}\label{lem-tail}
Let $0<\alpha\le2$, $R\ge0$, and let $\Psi:[0,\infty)\to[0,\infty)$ be measurable and non-increasing on $[R,\infty)$. There exists $c_2=c_2(\mathbb G,\alpha)>0$ such that, for $0<\tau\le1$,
$$
\big[e^{-\tau(-\mathcal L)^{\frac\alpha2}}\Psi(d(0,\cdot))\big](x)\ge c_2\,\Psi\big(d(0,x)+1\big)\qquad\text{whenever }d(0,x)\ge R+1 .
$$
\end{lemma}
\begin{proof}
Let $d(0,x)\ge R+1$ and $y\in B(x,\tau^{1/\alpha})$. Then $R\le d(0,x)-\tau^{1/\alpha}<d(0,y)<d(0,x)+\tau^{1/\alpha}\le d(0,x)+1$, so that $\Psi(d(0,y))\ge\Psi(d(0,x)+1)$. Moreover, $|y^{-1}\circ x|_{\mathbb G}\le c_0d(y,x)\le c_0\tau^{1/\alpha}$, so that, by \eqref{kernel-lower-local}, $h^\alpha_\tau(y^{-1}\circ x)\ge c(c_0)\tau^{-Q/\alpha}$. Integrating over $B(x,\tau^{1/\alpha})$, whose measure is $|B_1|\tau^{Q/\alpha}$, we obtain 
\begin{align*}
\big[e^{-\tau(-\mathcal L)^{\frac\alpha2}}\Psi(d(0,\cdot))\big](x) &\geq \int_{B(x,\tau^{1/\alpha})}h^\alpha_\tau(y^{-1}\circ x)\,\Psi(d(0,y))\,dy \\
&\geq c(c_0)\,\tau^{-\frac Q\alpha}|B_1|\,\tau^{\frac Q\alpha} \Psi\big(d(0,x)+1\big) ,
\end{align*}
which is the claim with
 $c_2=c(c_0)|B_1|$.
\end{proof}

We now prove Theorem~\ref{thm-nonexistence}. In all cases we argue by contradiction. Note that if $u$ is a solution on $(0,T)$, then, since $f\ge0$ and the kernel is positive, \eqref{mild-sol} gives
\begin{equation}\label{u-geq-linear}
u(t)\ge e^{-t(-\mathcal L)^{\frac{\alpha}{2}}}u_0\qquad\text{for every } t\in(0,T).
\end{equation}

\begin{proof}[Proof of Theorem~\ref{thm-nonexistence} \textbf{(a)}]
By the assumption that $\limsup_{t\to\infty} t^{-p^{\star}}f(t)=\infty$, there exists a sequence $\{\phi_n\}_{n\ge1}$ with $\phi_n\ge n$ and $f(\phi_n)\ge e^{n}\phi_n^{p^\star}$. Let
$$
\rho_n=(n^2\phi_n)^{-r/Q},\qquad u_n=2^Qc_\ast^{-1}\phi_n\chi_{\rho_n},\qquad u_0=\sum_{n=1}^\infty u_n ,
$$
where $c_\ast$ is the constant of Lemma~\ref{Lem1-1}.
Note that $ u_0\geq 0$ and $\|u_n\|_{L^r(\mathbb G)}=2^Qc_\ast^{-1}|B_1|^{1/r}\phi_n\rho_n^{Q/r}=2^Qc_\ast^{-1}|B_1|^{1/r}n^{-2}$. Therefore, $\|u_0\|_{L^r(\mathbb G)} \leq \sum_{n=1}^\infty \|u_n\|_{L^r(\mathbb G)} \leq  2^Qc_\ast^{-1}|B_1|^{1/r} \sum_{n=1}^\infty n^{-2} <\infty$, which implies that $u_0\in L^r(\mathbb G)$.

Assume that $u$ is a solution on $(0,T)$ for some $T>0$. Since $\rho_n\to0$, there exists $n_0$ such that $\rho_n^\alpha<T$ for $n\ge n_0$. Fix $n\ge n_0$. For $0<\sigma\le\rho_n^\alpha$ we have $\rho_n/(\rho_n+\sigma^{1/\alpha})\ge1/2$, so \eqref{u-geq-linear} and Lemma~\ref{Lem1-1} give
$$
u(\sigma) \ge e^{-\sigma(-\mathcal L)^{\frac{\alpha}{2}}}u_0\ge e^{-\sigma(-\mathcal L)^{\frac{\alpha}{2}}}u_n\ge 2^Q\phi_n\Big(\frac{\rho_n}{\rho_n+\sigma^{1/\alpha}}\Big)^Q\chi_{\rho_n+\sigma^{1/\alpha}}\ge\phi_n\chi_{\rho_n}.
$$
Since $f$ is non-decreasing and nonnegative, $f(u(\sigma))\ge f(\phi_n)\chi_{\rho_n}$ for $0<\sigma\le\rho_n^\alpha$. Let $t\in[\rho_n^\alpha/2,\rho_n^\alpha]$. Using \eqref{mild-sol}, \eqref{weight-lower} and Lemma~\ref{Lem1-1}, and noting that $(t-\sigma)^{1/\alpha}\le\rho_n$ for $0\le\sigma\le t$,
\begin{align*}
u(t)&\ge f(\phi_n)\int_0^t e^{-(t-\sigma)(-\mathcal L)^{\frac{\alpha}{2}}}\big(|\cdot|_{\mathbb G}^{-\gamma}\chi_{\rho_n}\big)\,d\sigma\\
&\ge c_0^{-\gamma}\rho_n^{-\gamma}f(\phi_n)\int_0^t e^{-(t-\sigma)(-\mathcal L)^{\frac{\alpha}{2}}}\chi_{\rho_n}\,d\sigma\\
&\ge c_\ast c_0^{-\gamma}\rho_n^{-\gamma}f(\phi_n)\int_0^t \Big(\frac{\rho_n}{\rho_n+(t-\sigma)^{1/\alpha}}\Big)^Q\chi_{\rho_n+(t-\sigma)^{1/\alpha}}\,d\sigma\\
&\ge 2^{-Q}c_\ast c_0^{-\gamma}\,t\,\rho_n^{-\gamma}f(\phi_n)\chi_{\rho_n}
\ge 2^{-Q-1}c_\ast c_0^{-\gamma}\,\rho_n^{\alpha-\gamma}f(\phi_n)\chi_{\rho_n}.
\end{align*}
Since $\frac rQ\big(\alpha-\gamma+\frac Qr\big)=p^\star$, we have $\rho_n^{\alpha-\gamma+Q/r}=(n^2\phi_n)^{-p^\star}$, and therefore
$$
\|u(t)\|_{L^r(\mathbb G)}\ge C\rho_n^{\alpha-\gamma+Q/r}f(\phi_n)=C(n^2\phi_n)^{-p^\star}f(\phi_n)\ge C\,e^{n}n^{-2p^\star}
$$
for all $t\in[\rho_n^\alpha/2,\rho_n^\alpha]$, with $C>0$ independent of $n$. Since the right-hand side tends to infinity as $n\to\infty$, $u\notin L^\infty((0,T),L^r(\mathbb G))$, a contradiction.
\end{proof}

\begin{proof}[Proof of Theorem~\ref{thm-nonexistence} \textbf{(b)}] Since $\gamma<Q/r$ by hypothesis, we may define $\omega=1-\gamma r/Q\in(0,1)$. By the assumption that $\limsup_{t\to0^+}t^{-(1-\gamma r/Q)}f(t)=\infty$, there exists a sequence $\{\sigma_n\}_{n\ge1}$ with $0<\sigma_n\le n^{-2}$ and $f(\sigma_n)\ge e^n\sigma_n^{\omega}$. Let
$$
\rho_n=(n^2\sigma_n)^{-r/Q}\ \ (\ge1),\qquad u_n=2^Qc_\ast^{-1}\sigma_n\chi_{\rho_n},\qquad u_0=\sum_{n=1}^\infty u_n ,
$$
where $c_\ast$ is the constant of Lemma~\ref{Lem1-1}. As in part $(a)$, $\|u_n\|_{L^r(\mathbb G)}=2^Qc_\ast^{-1}|B_1|^{1/r}n^{-2}$, so $0\le u_0\in L^r(\mathbb G)$.

Assume that $u$ is a solution on $(0,T)$ and let $T'=\min\{T,1\}$. For $0<\sigma< T'$ we have $\sigma^{1/\alpha}\le1\le\rho_n$, hence $\rho_n/(\rho_n+\sigma^{1/\alpha})\ge1/2$, and \eqref{u-geq-linear} and Lemma~\ref{Lem1-1} yield $u(\sigma)\ge e^{-\sigma(-\mathcal L)^{\frac{\alpha}{2}}}u_n\ge\sigma_n\chi_{\rho_n}$. Thus $f(u(\sigma))\ge f(\sigma_n)\chi_{\rho_n}$ for $0<\sigma<T'$. Arguing as in part $(a)$, for every $t\in(0,T')$,
\begin{align*}
u(t)&\ge c_\ast c_0^{-\gamma}\rho_n^{-\gamma}f(\sigma_n)\int_0^t\Big(\frac{\rho_n}{\rho_n+(t-\sigma)^{1/\alpha}}\Big)^Q\chi_{\rho_n+(t-\sigma)^{1/\alpha}}\,d\sigma\\
&\ge 2^{-Q}c_\ast c_0^{-\gamma}\,t\,\rho_n^{-\gamma}f(\sigma_n)\chi_{\rho_n}.
\end{align*}
Since $\rho_n^{Q/r-\gamma}=(n^2\sigma_n)^{-\omega}$, we conclude that
$$
\|u(t)\|_{L^r(\mathbb G)}\ge C\,t\,f(\sigma_n)\rho_n^{Q/r-\gamma}=C\,t\,(n^2\sigma_n)^{-\omega}f(\sigma_n)\ge C\,t\,e^n n^{-2\omega}\longrightarrow\infty
$$
as $n\to\infty$, for every $t\in(0,T')$. This contradicts $u\in L^\infty((0,T),L^r(\mathbb G))$.
\end{proof}

\begin{proof}[Proof of Theorem~\ref{thm-nonexistence} \textbf{(c)}]
Let $r=1$ and $q_1=1+\frac{\alpha-\gamma}{Q}=p^\star(\alpha,\gamma,1)>1$. By Lemma~\ref{lem9} $(ii) \Rightarrow(i)$ with $q=q_1$, there exist $\theta>1$ and $\{s_k\}_{k\ge1}\subset(0,\infty)$ with $s_{k+1}\ge\theta s_k$ and $\sum_{k}s_k^{-q_1}f(s_k)=\infty$. Since $s_k\to\infty$, discarding finitely many terms we may assume that $s_1\ge1$. Set 
\begin{equation}\label{a-choice-nonexist}
    a=\frac{2(Q-\gamma)+2\alpha}{Q}
\end{equation}
 and choose a strictly increasing sequence $\{k_n\}_{n\ge1}$ such that
\begin{equation}\label{choice-kn}
\sum_{j=1}^{k_n}s_j^{-q_1}f(s_j)\ge n^{a+1},\qquad n\ge1 .
\end{equation}
Let $\psi_n=(n^2s_{k_n+1})^{1/Q}$, so that $\psi_n\to\infty$, and
$$
u_0=2^Qc_\ast^{-1}\sum_{n=1}^\infty n^{-2}\psi_n^Q\chi_{1/\psi_n} \geq 0.
$$
Since $\|\psi_n^Q\chi_{1/\psi_n}\|_{L^1(\mathbb G)}=|B_1|$, we have $ \|u_0\|_{L^1(\mathbb G)} \leq 2^Qc_\ast^{-1} |B_1|\sum_{n=1}^\infty n^{-2}<\infty$, and hence
$u_0\in L^1(\mathbb G)$.

Assume that $u$ is a solution on $(0,T)$ and fix $t\in(0,T)$. Let $n$ be so large that $\psi_n^{-\alpha}<t$, and let $\sigma\in[\psi_n^{-\alpha},t]$. Writing $R_\sigma=\psi_n^{-1}+\sigma^{1/\alpha}$, we have $\sigma^{1/\alpha}\le R_\sigma\le2\sigma^{1/\alpha}$. Combining this with \eqref{u-geq-linear} and Lemma~\ref{Lem1-1}, we obtain
$$
u(\sigma)\ge 2^Qc_\ast^{-1}n^{-2}\psi_n^Q\,e^{-\sigma(-\mathcal L)^{\frac{\alpha}{2}}}\chi_{1/\psi_n}\ge 2^Qn^{-2} \psi_n^Q\psi_n^{-Q} R_\sigma^{-Q}\chi_{R_\sigma}\ge n^{-2}\sigma^{-Q/\alpha}\chi_{R_\sigma}.
$$
Hence $f(u(\sigma))\ge f(n^{-2}\sigma^{-Q/\alpha})\chi_{R_\sigma}$, and, by \eqref{weight-lower}, $|x|_{\mathbb G}^{-\gamma}\chi_{R_\sigma} \geq c_0^{-\gamma}R_\sigma^{-\gamma}\chi_{R_\sigma} \geq  c_0^{-\gamma}2^{-\gamma}\sigma^{-\gamma/\alpha}\chi_{R_\sigma}$. Using \eqref{mild-sol} and Lemma~\ref{Lem1-1},
\begin{align*}
u(t)\ge c_\ast c_0^{-\gamma}2^{-\gamma}\int_{\psi_n^{-\alpha}}^t\sigma^{-\gamma/\alpha}f(n^{-2}\sigma^{-Q/\alpha})\Big(\frac{R_\sigma}{R_\sigma+(t-\sigma)^{1/\alpha}}\Big)^Q\chi_{R_\sigma+(t-\sigma)^{1/\alpha}}\,d\sigma .
\end{align*}
For $\sigma\in[\psi_n^{-\alpha},t]$ we have 
$$  C_\alpha t^{1/\alpha}  \leq \sigma^{1/\alpha}+(t-\sigma)^{1/\alpha} \leq  R_\sigma+(t-\sigma)^{1/\alpha}\leq 2\sigma^{1/\alpha}+t^{1/\alpha} \leq 3t^{1/\alpha}, $$
where $C_\alpha=\min\{1,2^{1-1/\alpha}\}$. Therefore
\begin{align*}
    u(t) &\geq C\, \chi_{C_\alpha t^{1/\alpha}}\int_{\psi_n^{-\alpha}}^t\sigma^{-\gamma/\alpha}f(n^{-2}\sigma^{-Q/\alpha})\, \Big(\frac{ \sigma^{1/\alpha}}{3t^{1/\alpha}}\Big)^Q\,d\sigma\\
   &\geq  
    C\,t^{-Q/\alpha}\chi_{C_\alpha t^{1/\alpha}}\int_{\psi_n^{-\alpha}}^t\sigma^{\frac{Q-\gamma}{\alpha}}f(n^{-2}\sigma^{-Q/\alpha})\,d\sigma ,
\end{align*}
and, integrating over $\mathbb G$ and using the change of variables $\tau=n^{-2}\sigma^{-Q/\alpha}$,
$$
\|u(t)\|_{L^1(\mathbb G)}\ge C\int_{\psi_n^{-\alpha}}^t\sigma^{\frac{Q-\gamma}{\alpha}}f(n^{-2}\sigma^{-Q/\alpha})\,d\sigma
=C\,n^{-a}\int_{n^{-2}t^{-Q/\alpha}}^{s_{k_n+1}}\tau^{-q_1-1}f(\tau)\,d\tau ,
$$
with $C>0$ independent of $n$, and $a$ defined in \eqref{a-choice-nonexist}. Let $J=J(t)=\min\{j;\ s_j\ge t^{-Q/\alpha}\}$. For $n$ large, $k_n\ge J$ and, since $f$ is non-decreasing and $s_{j+1}\ge\theta s_j$,
\begin{align*}
    \int_{n^{-2}t^{-Q/\alpha}}^{s_{k_n+1}}\tau^{-q_1-1}f(\tau)\,d\tau &\ge\sum_{j=J}^{k_n}f(s_j)\int_{s_j}^{s_{j+1}}\tau^{-q_1-1}\,d\tau\\
    & =\sum_{j=J}^{k_n}s_j^{-q_1}f(s_j) \left(  \frac{1-({s_{j+1}}/{s_j})^{-q_1}}{q_1}\right) 
\ge\frac{1-\theta^{-q_1}}{q_1}\sum_{j=J}^{k_n}s_j^{-q_1}f(s_j).
\end{align*}

By \eqref{choice-kn}, we obtain
$$
\|u(t)\|_{L^1(\mathbb G)}\ge C\,n^{-a}\Big(n^{a+1}-\sum_{j=1}^{J-1}s_j^{-q_1}f(s_j)\Big)\longrightarrow\infty\qquad(n\to\infty).
$$
Since $t\in(0,T)$ was arbitrary, $u\notin L^\infty((0,T),L^1(\mathbb G))$, a contradiction.
\end{proof}

\begin{proof}[Proof of Theorem~\ref{thm-nonexistence} \textbf{(d)}]
Let $\gamma=Q/r$. Since $\gamma<Q$, we have $r>1$. By the assumption  that $\limsup_{t\to0^+}f(t)\,\big(\log\frac1t\big)^{1/r}=\infty$, there exists a sequence $\{\sigma_n\}_{n\ge1}$ with $0<\sigma_n\le n^{-4}$ and
$$
f(\sigma_n)\Big(\log\frac1{\sigma_n}\Big)^{1/r}\ge e^n .
$$
Let $\rho_n$, $u_n$ and $u_0$ be defined as in the proof of part $(b)$, that is, $\rho_n=(n^2\sigma_n)^{-r/Q}$, $u_n=2^Qc_\ast^{-1}\sigma_n\chi_{\rho_n}$ and $u_0=\sum_nu_n$, so that $0\le u_0\in L^r(\mathbb G)$. Since $n^2\le\sigma_n^{-1/2}$, we have $\rho_n\ge\sigma_n^{-r/(2Q)}\ge1$ and
\begin{equation}\label{log-rho}
\log\rho_n\ge\frac{r}{2Q}\log\frac1{\sigma_n}.
\end{equation}
Assume that $u$ is a solution on $(0,T)$ and let $T'=\min\{T,1\}$. Exactly as in the proof of part $(b)$, $f(u(s))\ge f(\sigma_n)\chi_{\rho_n}$ for $0<s<T'$. Fix $t\in(0,T')$ and let $n$ be so large that $\rho_n\ge4$. Let $x\in\mathbb G$ with $t^{1/\alpha}\le d(0,x)\le\rho_n/2$. For $s\in(0,t/2)$ we have $(t-s)^{1/\alpha}\le t^{1/\alpha}\le d(0,x)$, so that \eqref{mild-sol} and Lemma~\ref{lem-annulus} give
$$
u(t,x)\ge f(\sigma_n)\int_0^{t/2}\big[e^{-(t-s)(-\mathcal L)^{\frac{\alpha}{2}}}\big(|\cdot|_{\mathbb G}^{-\gamma}\chi_{\rho_n}\big)\big](x)\,ds\ge\frac{c_1}{2}\,t\,f(\sigma_n)\,d(0,x)^{-\gamma}.
$$
Since $-\gamma r=-Q$, 
applying \eqref{polar} with $\varphi$ given by
$$
\varphi(s)=
\begin{cases}
s^{-Q}, & t^{1/\alpha}\leq s\leq \rho_n/2,\\
0, & 0\leq s<t^{1/\alpha} \mbox{ or } s>\rho_n/2,
\end{cases}
$$
 yields
\begin{align*}
\|u(t)\|_{L^r(\mathbb G)}^r& \geq \int_{\{t^{1/\alpha}\le d(0,x)\le\rho_n/2\}} |u(t,x)|^rdx\\
&\ge\Big(\frac{c_1}{2}\,t\,f(\sigma_n)\Big)^r\int_{\{t^{1/\alpha}\le d(0,x)\le\rho_n/2\}}d(0,x)^{-Q}\,dx\\
&= \Big(\frac{c_1}{2}\,t\,f(\sigma_n)\Big)^r  Q|B_1| \int_{t^{1/\alpha}}^{\rho_n/2}s^{-1}ds\\
&=\Big(\frac{c_1}{2}\,t\,f(\sigma_n)\Big)^rQ|B_1|\log\frac{\rho_n}{2t^{1/\alpha}} .
\end{align*}
Since $t\le1$, by \eqref{log-rho} we have $\log\frac{\rho_n}{2t^{1/\alpha}}\ge\log\rho_n-\log2\ge\frac{r}{4Q}\log\frac1{\sigma_n}$ for $n$ large. Therefore
$$
\|u(t)\|_{L^r(\mathbb G)}\ge C\,t\,f(\sigma_n)\Big(\log\frac1{\sigma_n}\Big)^{1/r}\ge C\,t\,e^n\longrightarrow\infty\qquad(n\to\infty),
$$
with $C>0$ independent of $n$, for every $t\in(0,T')$. This contradicts $u\in L^\infty((0,T),L^r(\mathbb G))$. Finally, if $f(0)>0$, then $f(t)(\log\frac1t)^{1/r}\ge f(0)(\log\frac1t)^{1/r}\to\infty$ as $t\to0^+$.
\end{proof}

\begin{proof}[Proof of Theorem~\ref{thm-nonexistence} \textbf{(e)}]
Let $\omega=1-\frac{\gamma r}{Q}\in[0,1)$. By assumption, there exist $\mu_0>0$ and $\varepsilon_0\in(0,e^{-1})$ such that
\begin{equation}\label{f-lower-zero}
f(t)\ge\mu_0\,t^{\omega}\Big(\log\frac1t\Big)^{-k}\qquad\text{for }0<t\le\varepsilon_0 .
\end{equation}
We choose $b>1/r$ such that $(b\omega+k)r\le1$. This is possible: if $\omega=0$, then $kr\le r\gamma/Q=1$ and any $b>1/r$ works. If $\omega>0$, then $\omega+kr<\omega+\gamma r/Q=1$, and we may take $b>1/r$ close enough to $1/r$.

For $R_0\ge e$ to be chosen, let $\psi(\rho)=\rho^{-Q/r}(\log\rho)^{-b}$ for $\rho\ge R_0$, $\psi(\rho)=0$ for $0\le\rho<R_0$, and $$u_0(x)=\psi(d(0,x)) \geq 0.$$
The function $\psi$ is non-increasing on $[R_0,\infty)$, and, by \eqref{polar} with $\varphi = \psi^r$,
$$
\|u_0\|_{L^r(\mathbb G)}^r=Q|B_1|\int_{R_0}^\infty\rho^{-1}(\log\rho)^{-br}\,d\rho<\infty,
$$
since $br>1$, which implies that $u_0\in L^r(\mathbb G)$. 

For $\rho\ge2$ we have $\rho+1\le2\rho$ and $\log(\rho+1)\le2\log\rho$, so that $\psi(\rho+1)\ge c_3\psi(\rho)$ for $\rho\ge R_0+1$, with $c_3=2^{-Q/r-b}$. Moreover, by the definition of $\psi$, for each fixed $c>0$ there is $C>0$ such that $\log\frac{1}{c\psi(\rho)}\le C\log\rho$ for all $\rho\ge R_0$ with $c\psi(\rho)<1$. Finally, we choose $R_0\ge e$ so large that $c_2c_3\psi(R_0)\le\varepsilon_0$, where $c_2$ is the constant of Lemma~\ref{lem-tail}.

Assume that $u$ is a solution on $(0,T)$, and let $T'=\min\{T,1\}$. Let $D=\{x\in\mathbb G;\ d(0,x)\ge R_0+1\}$. By \eqref{u-geq-linear} and Lemma~\ref{lem-tail} with $R=R_0$, for $0<s<T'$ and $x\in D$,
$$
u(s,x)\ge  [e^{-s(-\mathcal L)^{\frac{\alpha}{2}}}u_0](x)= [e^{-s(-\mathcal L)^{\frac\alpha2}}\psi(d(0,\cdot))](x)\ge c_2\,\psi(d(0,x)+1)\ge c_2c_3\,\psi(d(0,x)) ,
$$
and $c_2c_3\psi(d(0,x))\le\varepsilon_0$. Since $f$ is non-decreasing, \eqref{f-lower-zero} gives, for $x\in D$,
$$
f(u(s,x))\ge f\big(c_2c_3\psi(d(0,x))\big)\ge c_4\,\psi(d(0,x))^{\omega}\big(\log d(0,x)\big)^{-k},
$$
with $c_4>0$ independent of $s$ and $x$. Together with $|x|_{\mathbb G}^{-\gamma}\ge c_0^{-\gamma}d(0,x)^{-\gamma}$, this yields $|x|_{\mathbb G}^{-\gamma}f(u(s,x))\ge\Psi_1(d(0,x))$ for $0<s<T'$, where
$$
\Psi_1(\rho)=c_0^{-\gamma}c_4\,\rho^{-\gamma}\psi(\rho)^{\omega}(\log\rho)^{-k}\ \ \text{for }\rho\ge R_0+1,\qquad\Psi_1(\rho)=0\ \ \text{for }0\le\rho<R_0+1 .
$$
The function $\Psi_1$ is non-increasing on $[R_0+1,\infty)$, and, since $\gamma+\omega Q/r=Q/r$,
$$
\Psi_1(\rho) = c_0^{-\gamma}c_4\,\rho^{-\gamma} [ \rho^{-Q/r}(\log\rho)^{-b}]^{\omega}(\log\rho)^{-k} =c_0^{-\gamma}c_4\,\rho^{-Q/r}(\log\rho)^{-(b\omega+k)},\qquad\rho\ge R_0+1 .
$$
As above, $\Psi_1(\rho+1)\ge c_5\Psi_1(\rho)$ for $\rho\ge R_0+2$. Fix $t\in(0,T')$. By \eqref{mild-sol} and Lemma~\ref{lem-tail} with $R=R_0+1$, for $d(0,x)\ge R_0+2$,
\begin{align*}
u(t,x)&\ge\int_0^t\big[e^{-(t-s)(-\mathcal L)^{\frac\alpha2}}\Psi_1(d(0,\cdot))\big](x)\,ds\\
&\ge c_2\,t\,\Psi_1(d(0,x)+1)\ge c_2c_5\,t\,\Psi_1(d(0,x)).
\end{align*}
Therefore, by \eqref{polar} with $\varphi = \Psi_1^r$,
$$
\|u(t)\|_{L^r(\mathbb G)}^r\ge(c_2c_5t)^rQ|B_1|\,(c_0^{-\gamma}c_4)^r\int_{R_0+2}^\infty\rho^{-1}(\log\rho)^{-(b\omega+k)r}\,d\rho=\infty,
$$
because $(b\omega+k)r\le1$. Thus $u(t)\notin L^r(\mathbb G)$ for every $t\in(0,T')$, which contradicts $u\in L^\infty((0,T),L^r(\mathbb G))$.
\end{proof}

\section{Future directions}
 Several questions are left for further investigation. First, although the behaviour of $f$ near the origin is now sharp for power-like nonlinearities, a gap remains for nonlinearities that differ from the critical power by logarithmic factors, both when $\gamma<Q/r$ and when $\gamma=Q/r$ (see Remark~\ref{rem-main} $(a)$); closing it would probably require existence results in finer function spaces, such as Lorentz or Orlicz spaces. Second, our uniqueness result (Theorem~\ref{thm-uniqueness}) requires $r>1$ and holds in a restricted class; uniqueness for $r=1$ and unconditional uniqueness are not addressed (see \cite{Laister2} for well-posedness in $L^1$ in the Euclidean case without weight). Finally, we do not consider sign-changing initial data.

\subsection*{Acknowledgment}
R. Castillo is supported by ANID-FONDECYT project No.\ 11220152.
R. Freire is partially supported by UESB under grant No. 027/2025.
M. Loayza is partially supported by MATH-AMSUD project 21-MATH-03 (CTMicrAAPDEs), CAPES-PRINT 88887.311962/2018-00, CAPES/COFECUB 88887.879175/2023-00 and CNPq 313382/2023-9 (Brazil).

\end{document}